\documentclass[12pt, a4paper]{amsart}
\usepackage{amsmath, amsthm, amstext, amsbsy, amssymb}
\usepackage{mathrsfs}

\usepackage[backend=biber, style=alphabetic, sorting=nyt, nohashothers=true, maxbibnames=99, maxalphanames=99, giveninits=true]{biblatex}
\usepackage{xcolor}                 
\usepackage[shortlabels]{enumitem} 

\usepackage[a4paper, margin=2.5cm]{geometry}

\usepackage{hyperref} 				
\hypersetup{						
	colorlinks=true,
	linkcolor=blue,
	citecolor=red,
}

\usepackage{pgfplots}
\pgfplotsset{compat=1.18}

\allowdisplaybreaks[1]		   			

\newtheorem{prop}{Proposition}
\newtheorem{lem}{Lemma}
\newtheorem{thrm}{Theorem}

\newtheorem*{thrm*}{Theorem}
\newtheorem{thrmm}{Theorem}
 
\newtheorem{crl}{Corollary}
\newtheorem{rmk}{Remark}

\theoremstyle{definition}  
\newtheorem{definition}{Definition}

\renewcommand{\le}{\leqslant}
\renewcommand{\ge}{\geqslant}

\let\intt\int
\renewcommand{\int}{\intt\limits}

\newcommand{\C}{\mathbb{C}} 						
\newcommand{\D}{\mathbb{D}} 						
\newcommand{\R}{\mathbb{R}}		                    
\newcommand{\T}{\mathbb{T}}	 					
\newcommand{\Z}{\mathbb{Z}}	 					    
\renewcommand{\H}{\mathcal{H}}                      

\renewcommand{\a}{\alpha}									
\renewcommand{\b}{\beta}									
\newcommand{\g}{\gamma}						                
\newcommand{\G}{\Gamma}		                                
\newcommand{\de}{\delta}									
\newcommand{\e}{\varepsilon}								
\newcommand{\z}{\zeta}										
\renewcommand{\t}{\theta}									
\renewcommand{\l}{\lambda}									
\renewcommand{\L}{\Lambda}									
\let\originalnu\nu											
\renewcommand{\nu}{\originalnu} 					        
\newcommand{\f}{\varphi}									

\DeclareMathOperator{\conv}{conv}							

\renewcommand{\Re}{\operatorname{Re}}		    	
\newcommand{\essinf}{\mathrm{essinf}}
\newcommand{\esssup}{\mathrm{esssup}}	

\DeclareMathOperator{\sgn}{sgn}

\newcommand{\PW}{\operatorname{PW}}

\renewcommand{\emptyset}{\varnothing}

\title
{On the Paley--Wiener constant for bounded spectra}

\author{Evgeny Abakumov}
\address{
Univ Gustave Eiffel, Univ Paris Est Créteil, CNRS, LAMA UMR8050 F-77447 Marne-la-Vallée, France
}
\email{evgueni.abakoumov@univ-eiffel.fr}

\author{Yurii Belov}
\address{
Department of Mathematics and Computer Science, St. Petersburg State University, 14th Line 29b, Vasilyevsky Island, St. Petersburg, Russia, 199178
}
\email{j\_b\_juri\_belov@mail.ru}

\author{Mikhail Mironov}
\address{
Univ Gustave Eiffel, Univ Paris Est Créteil, CNRS, LAMA UMR8050 F-77447 Marne-la-Vallée, France
}
\email{mikhail.mironov2@univ-eiffel.fr}



\begin{document}

\begin{abstract} 

We determine the exact value of the Paley--Wiener constant for certain $L^2(S)$ spaces, where $S$ is a bounded set. We also obtain sharp estimates for the lower Riesz constant for perturbed bases.

\end{abstract} 

\maketitle

\section{Introduction}
    It is well-known that the exponential system with integer frequencies $(e^{int})_{n \in \Z}$ is an orthogonal basis in $L^2(-\pi, \pi)$. On the other hand, it is clear that every orthogonal basis of exponentials in $L^2(-\pi, \pi)$ has frequencies $\Z + c$ for some $c \in \R$. Let us consider an arbitrary discrete set of frequencies $\L \subset \R$. If all we want to have is a Fourier-type expansion
    \begin{equation} \label{eq: generalized Fourier series}
        f(t) \sim \sum_{\l \in \L} c_{\l} e^{i \l t},
    \end{equation}
    then the orthogonality condition on the exponentials is too restrictive. We say that an exponential system $E_{\L} = (e^{i \l t})_{\l \in \L}$ is \emph{an unconditional basis} if the Fourier coefficients $c_{\l}$ in \eqref{eq: generalized Fourier series} are uniquely determined by a function $f$ and the respective Fourier series converges in norm to $f$ regardless of the order of summation.
    The problem of characterizing sets $\L$ that yield unconditional bases was posed in the 1930s by R. Paley and N. Wiener \cite{paley1934fourier} and it was resolved in 1979 by B. Pavlov in terms of Muckenhoupt's condition, see \cites[Lecture 23]{levin1996lectures}{pavlov1979basicity}{hruvsvcev2006unconditional}{ minkin1991reflection}{lyubarskii1997complete}. 

    We will consider unconditional exponential bases in spaces $L^2(S)$, where $S \subset \R$ is a bounded set. In such generality, it is difficult to hope for a basicity criterion. Even when $S$ is a union of two intervals the problem is very difficult, see \cite{kohlenberg1953exact, bezuglaya1993sampling, belov2024exponential}. For more complicated sets $S$, only specific examples are known, see \cite{seip1995simple, lyubarskii1996sampling, kozma2015combining}. Note that for an arbitrary bounded set $S$, an unconditional basis of exponentials with real frequencies may not even exist, see \cite{kozma2023set, lee2026countable}.

    We will focus on the perturbative version of the problem. Specifically, the problem is to determine which perturbations of an orthogonal exponential basis remain an unconditional basis. For a single interval, this problem was completely resolved by M. Kadets \cite{kadets1964exact}, also see \cites{paley1934fourier}{Duffin}[Chapter 4]{levinson1940gap}. We state the celebrated Kadets' $1/4$-theorem:
    \begin{thrmm}[Kadets, 1964 \cite{kadets1964exact}]
        Suppose $\L = (\l_n)_{n \in \Z}$ is a perturbation of the integers $\l_n = n + \de_n, \ n \in \Z$. If
        \begin{equation} \label{eq: Kadets' condition}
            \sup_{n \in \Z} |\de_n| = r < 1/4   
        \end{equation}
        then $E_{\L}$ is an unconditional basis in $L^2(-\pi, \pi)$. Moreover, $1/4$ is sharp, which means that it cannot be replaced by any larger constant.
    \end{thrmm}  
    The best possible constant, i.e. $1/4$, is called \emph{the Paley--Wiener constant} for the space $L^2(-\pi, \pi)$. 
    The problem of finding the Paley--Wiener constant for various spaces has been studied for over 60 years.
    Kadets-type theorems include, for example, \cites[Theorem 1.2]{pont2026gabor} for shift-invariant spaces in Gabor analysis, or \cite[Example 1]{belov2011discrete} for discrete Hilbert transforms. 

    A natural extension of Kadets' theorem is the theorem of Avdonin \cite{avdonin1977riesz} that replaces the uniform condition \eqref{eq: Kadets' condition} on perturbations $(\de_n)_{n \in \Z}$ by a block average
    \begin{equation*}
        \sup_{n \in \Z} \frac{1}{N} \left| \sum_{k = n + 1}^{n + N} \de_k \right|,
    \end{equation*}
    see \cite{alemany2025lower} for a recent quantitative version of Avdonin's theorem.
    What turns out to be surprising is that for certain spaces this type of condition becomes a characterization, see \cite[Theorem 1.3]{baranov2022complete} for shift-invariant spaces for the Gaussian window, and \cite{SmallFock, OmariCISb, OmariCIS, CISMironov25, KellayOmari26} for small Fock spaces.
    
    Nevertheless, for disconnected subsets of $\R$, finding the exact value of the Paley--Wiener constant remained an open question. In this paper, we determine it for certain sets $S$.

    We consider the case when $(e^{int})_{n \in \Z}$ is an unconditional basis in $L^2(S)$. It is not difficult to characterize such sets $S$, see Lemma \ref{lem: orth = riesz = partition}.
    It will also be convenient for us to study Riesz bases instead of unconditional bases. It is well-known that these are equivalent concepts (up to renormalization in the case of complex frequencies). Let us recall the definition of a Riesz basis.
    \begin{definition}
        A system of vectors $(v_j)_{j \ge 1}$ in a Hilbert space $\H$ is called \emph{a Riesz basis} if the system is complete and is \emph{a Riesz sequence}, that is, there exist $A, B > 0$ such that for any finitely supported sequence $(c_j)_{j \ge 1}$, there is an equivalence of norms: 
	\begin{equation*}
		A \sum_{j \ge 1} |c_j|^2 \le \left\| \sum_{j \ge 1} c_j v_j \right\|^2 \le B \sum_{j \ge 1} |c_j|^2
	\end{equation*}
    \end{definition}
    Clearly, an orthonormal basis is a Riesz basis.
    For a system of vectors $V = (v_j)_{j \ge 1}$ in a Hilbert space $\H$ let us define its lower and upper Riesz constants respectively:
    \begin{align*}
        A_V &= \inf \left\{ \frac{\left\| \sum_{j \ge 1} c_j v_j \right\|^2_{\H}}{\sum_{j \ge 1} |c_j|^2}: \text{for finitely supported } (c_j)_{j \ge 1} \ne 0 \right\}, \\
        B_V &= \sup \left\{ \frac{\left\| \sum_{j \ge 1} c_j v_j \right\|^2_{\H}}{\sum_{j \ge 1} |c_j|^2}: \text{for finitely supported } (c_j)_{j \ge 1} \ne 0 \right\}.
    \end{align*}
    In this way, $V$ is a Riesz sequence if and only if $0 < A_V \le B_V < \infty$.

    Throughout the paper we fix the measure for $L^2(S)$ to be normalized, i.e.,
    \begin{equation*}
        \| f \|^2_{L^2(S)} = \int_{S} |f(t)|^2 \frac{dt}{|S|}.
    \end{equation*}

    It is well-known that sufficiently small perturbations of a Riesz basis of exponentials remain Riesz bases:
    \begin{thrmm} \label{thrmm: Golovin}
        Let $S \subset \R$ be bounded.  
        Suppose that a set of frequencies $\G = (\g_n)_{n \in \Z} \subset \R$ yields an exponential Riesz basis $E_{\G}$ in $L^2(S)$. Then there exists $r_0 > 0$ (that depends on $\G$ and $S$) such that for any perturbation $\L = (\l_n)_{n \in \Z}$, $\l_n = \g_n + \de_n, \ n \in \Z$, if
        \begin{equation*}
            \sup_{n \in \Z} |\de_n| = r < r_0,    
        \end{equation*}
        then $E_{\L}$ is a Riesz basis in $L^2(S)$.
    \end{thrmm}
    We call the supremum of such $r_0$ \emph{the Paley--Wiener constant} for $\G$ (or $E_{\G}$) and $S$ (or $L^2(S)$), and denote it by $r_{\PW}$. 
    The original theorem of Paley and Wiener, \cite[Theorem XXXVIII, Chapter VII]{paley1934fourier}, shows that $r_{\PW} \ge \frac{1}{\pi^2} > 0$ for $\G = \Z$ and $S = [-\pi, \pi]$.
    Theorem \ref{thrmm: Golovin} shows that $r_{\PW} > 0$.

    Let us introduce some notation. 
    We will reserve the letter $E$ to refer to sets $S$ such that $E_{\Z}$ is a Riesz basis in $L^2(S)$.
    For a fixed set $S$ and $\L \subset \R$, we denote by $A_{\L}$ and $B_{\L}$ the respective Riesz constants $A_{E_{\L}}$ and $B_{E_{\L}}$ of the system $E_{\L}$ in $L^2(S)$.

    \begin{definition}
        Suppose $\L_{\de}$ is a $\de$-perturbation of $\Z$, that is, $\L_{\de} = (\l_n)_{n \in \Z}$ and $\l_n = n + \de_n$. For any $r \ge 0$, we introduce a notation for the worst lower Riesz constant among all perturbations with $\| \de \|_{\infty} \le r$:
        \begin{equation*}
            A(r) = \inf_{\| \de \|_{\infty} \le r} A_{\L_\de}.
        \end{equation*}
    \end{definition}
    It is clear that $A(r)$ is a nonincreasing function. Moreover, in Theorem \ref{thrm: perturbation of bases} we will prove that it is bounded away from $0$ for sufficiently small $r$.

    For a measurable set $E \subset \R$, we define the convex hull up to a set of measure $0$ as follows: $\conv E = [\essinf E, \esssup E]$. Let us denote by $L > 0$ the length of $\conv E$ normalized by $2 \pi$: $|\conv E| = \esssup E - \essinf E = 2 \pi L$. In the following theorem we assume some regularity near these ends. For simplicity, we will denote them simply by $\sup E$ and $\inf E$.

    \begin{thrm} \label{thrm: Perturbations of Z}
        Let $E \subset \R$ be a bounded measurable set such that $E_{\Z}$ is a Riesz basis in $L^2(E)$. Suppose that the ends of $E$ contain half-intervals, i.e., there exists a sufficiently small $l > 0$ such that $[\essinf E, \essinf E + l], [\esssup E - l, \esssup E] \subset E$. Then:

        \begin{itemize}
            \item If $L \in \Z/2$, then $r_{\PW} = \frac{1}{4L}$. Moreover, 
            \begin{equation*}
                A(r) = 1 - \sin(2\pi L r), \quad 0 \le r \le \frac{1}{4L}.
            \end{equation*}
            \item If $L \notin \Z/2$, then $r_{\PW} > \frac{1}{4L}$. Moreover,
            \begin{equation*}
                A(r) >  1 - \sin(2\pi L r) , \quad 0 < r \le \frac{1}{4L}.
            \end{equation*}
        \end{itemize}
    \end{thrm}
    \begin{rmk} \label{rmk: Bessel constant}
        The respective worst upper Riesz constant 
        \begin{equation*}
            B(r) = \sup_{\| \de \|_{\infty} \le r} B_{\L_\de}
        \end{equation*}
        is of much less interest. Nevertheless, we prove that it satisfies 
        \begin{align*}
            B(r) &\le \left( 1 + \frac{2 \sqrt{2}}{\pi} \right)^{2 [4 L r]} \left( 1 - \cos \frac{\pi}{4} \left\{4 L r \right\} + \sin \frac{\pi}{4} \left\{4 L r \right\} + \frac{\sin \frac{\pi}{4} \left\{4 L r \right\}}{\frac{\pi}{4} \left\{4 L r \right\}} \right)^2 \\
            &\le e^{2 \pi L r} , \quad r \ge 0, 
        \end{align*}
        which is uniformly bounded for $r \le \frac{1}{4L}$.
    \end{rmk}

    We note that the exact Paley--Wiener constant in the case when $E$ is a finite union of intervals and $L \in \Z$ was recently obtained by T. Alemany and O. Asipchuk in \cite{alemany2026sharpness} that came out during the final stages of preparation of the present paper. The proof that we give for this case was obtained independently of \cite{alemany2026sharpness} and the approach we use is different. Moreover, we cover all sets with regular ends and find the sharp bound for lower Riesz constants.
    
    \subsection*{Notation} 
        $A \lesssim B$ (equivalently $B \gtrsim A$) means that there is a constant $C > 0$ independent of the relevant variables such that $A \le CB$. We write $A \asymp B$ if both $A \lesssim B$ and $A \gtrsim B$.
    
    \subsection*{Organization of the paper}
        In Section \ref{sect: preliminaries}, we collect several results in preparation for the proof of Theorem \ref{thrm: Perturbations of Z}. In Section \ref{sect: proof of the main theorem}, we prove Theorem \ref{thrm: Perturbations of Z}: the general lower bound on the Paley--Wiener constant and $A(r)$ is proven in Subsection \ref{subsect: lower bound}; the case $L \in \Z/2$ is divided into two parts: $L \in \Z$ and $L \in 1/2 + \Z$, so that the cases $L \in \Z$, $L \notin \Z/2$ and $L \in 1/2 + \Z$ are treated in Subsections \ref{subsect: integer L}, \ref{subsect: not halfinteger L} and \ref{subsect: halfinteger L} respectively.
        
    \subsection*{Disclosure of AI use} 
    Several versions of ChatGPT were used for proofreading, assistance with literature search, and some numerical simulations and computations. 
    The main ideas were conceived by the authors over the course of the project’s 1.5-year duration.
    The text is entirely written by the authors and they take full responsibility for the accuracy of its contents.  

\section{Preliminaries} \label{sect: preliminaries}

    The constant $1/4$ that appears in Kadets' theorem is, in fact, the best constant one can hope for when perturbing $\Z$ in general.
    \begin{thrm}
        If $E_{\Z}$ is a Riesz basis in $L^2(E)$, then $r_{\PW} \le 1/4$.
    \end{thrm}
    \begin{proof}
        Suppose, for a contradiction, that $r_{\PW} > 1/4$. Let us shift $\Z_{\ge 0}$ by $1/4$ to the right and $\Z_{< 0}$ by $1/4$ to the left, we obtain a set $\L$ such that $E_{\L}$ is a Riesz basis. Take $\Z + 1/2$, let us shift $\Z_{\ge0} + 1/2$ by $1/4$ to the left and $\Z_{<0} + 1/2$ by $1/4$ to the right, we get $\L \cup \{ -1/4 \}$. But since $\Z + 1/2$ has the same Paley--Wiener constant as $\Z$, the system $E_{\L \cup \{ -1/4 \}}$ is also a Riesz basis, in contradiction to $E_{\L}$ being a basis.  
    \end{proof}

    The following is a quantitative version of Theorem \ref{thrmm: Golovin} that we prove using the argument of Duffin and Eachus \cite{Duffin}:
    \begin{thrm} \label{thrm: perturbation of bases}
        Let $S \subset \R$ be a bounded measurable set such that $\esssup S - \essinf S = 2 \pi L, \ L > 0$. 
        Suppose a set of frequencies $\G = (\g_n)_{n \in \Z} \subset \R$ yields a Riesz sequence $E_{\G}$ in $L^2(S)$ with respective constants $A_{\G}, B_{\G}$.
        Let $\L = (\l_n)_{n \in \Z}$ be a perturbation of $\G$: $\l_n = \g_n + \de_n$ satisfying $|\de_n| \le r, \ n \in \Z$ for an $r \ge 0$. Then the Riesz constants of $\L$ satisfy
        \begin{equation*}
            A_{\L}^{1/2} \ge A_{\G}^{1/2} - (e^{\pi L r} - 1) B_{\G}^{1/2}, \qquad B_{\L}^{1/2} \le e^{\pi L r} B_{\G}^{1/2}.
        \end{equation*}
        Moreover, if $E_{\G}$ is a Riesz basis, then $E_{\L}$ is also a Riesz basis whenever
        \begin{equation*}
            r < r_0 = \frac{\log \left( 1 + \frac{A_{\G}^{1/2}}{B_{\G}^{1/2}} \right)}{\pi L}.
        \end{equation*}
    \end{thrm}
    \begin{proof}
        By shifting $S$, we can assume that $\esssup S = - \essinf S = \pi L$.

        First, let us estimate $B_{\L}$. For any finitely supported sequence $(c_n)_{n \in \Z}$ we have
        \begin{align*}
            \left\| \sum_{n \in \Z} c_n e^{i \l_n t} \right\| 
            & = \left\| \sum_{n \in \Z} c_n e^{i \g_n t}e^{i \de_n t} \right\|
            = \left\| \sum_{n \in \Z} c_n e^{i \g_n t} \sum_{k \ge 0} \frac{i^k \de_n^k t^k}{k!} \right\| \\
            & \le \sum_{k \ge 0} \frac{1}{k!} \left\| t^k \sum_{n \in \Z} \de_n^k c_n e^{i \g_n t} \right\| \\
            & \le \sum_{k \ge 0} \frac{(\pi L)^k}{k!} \left\| \sum_{n \in \Z} \de_n^k c_n e^{i \g_n t} \right\| \\
            & \le \sum_{k \ge 0} \frac{(\pi L)^k}{k!} B_{\G}^{1/2}  \left( \sum_{n \in \Z} |\de_n^k c_n|^2 \right)^{1/2} \\
            & \le \sum_{k \ge 0} \frac{(\pi L r)^k}{k!} B_{\G}^{1/2}  \| c \|_{\ell^2(\Z)} = e^{\pi L r} B_{\G}^{1/2}  \| c \|_{\ell^2(\Z)}.
        \end{align*}
        This exactly means $B_{\L}^{1/2} \le e^{\pi L r} B_{\G}^{1/2}$.

        Let us proceed to the estimate of $A_{\L}$.
        On the linear span of $e^{i \g_n t}, \ n \in \Z$, let us define an operator $T$ that acts by
        \begin{equation*}
            T: e^{i \g_n t} \mapsto e^{i \g_n t} - e^{i \l_n t}, \quad n \in \Z.
        \end{equation*}
        Let us see that $T$ is bounded on this linear span. For any finitely supported sequence $(c_n)_{n \in \Z}$, we estimate similarly to before:
        \begin{align*}
            \left\| T \left( \sum_{n \in \Z} c_n e^{i \g_n t} \right) \right\| 
            & = \left\| \sum_{n \in \Z} c_n (e^{i \g_n t} - e^{i \l_n t}) \right\|
            = \left\| \sum_{n \in \Z} c_n e^{i \g_n t}(1 - e^{i \de_n t}) \right\| \\
            & = \left\| \sum_{n \in \Z} c_n e^{i \g_n t} \sum_{k \ge 1} \frac{i^k \de_n^k t^k}{k!} \right\| \\
            & \le \sum_{k \ge 1} \frac{(\pi L r)^k}{k!} B_{\G}^{1/2}  \| c \|_{\ell^2(\Z)} \\
            & \le (e^{\pi L r} - 1) \frac{B_{\G}^{1/2}}{A_{\G}^{1/2}} \left\| \sum_{n \in \Z}  c_n e^{i \g_n t} \right\|. 
        \end{align*}
        This means that $T$ can be extended to be an operator on the closed linear span of $e^{i \g_n t}, \ n \in \Z$ with 
        the norm bounded by $(e^{\pi L r} - 1) \frac{B_{\G}^{1/2}}{A_{\G}^{1/2}}$. Let us extend $T$ to $L^2(S)$ by defining it to be $0$ on the orthogonal complement so that we have the same bound
        \begin{equation*}
            \| T \| \le (e^{\pi L r} - 1) \frac{B_{\G}^{1/2}}{A_{\G}^{1/2}}.
        \end{equation*}
        Note that if 
        \begin{equation*}
            r \ge r_0 = \frac{\log \left( 1 + \frac{A_{\G}^{1/2}}{B_{\G}^{1/2}} \right)}{\pi L},
        \end{equation*}
        then there is nothing to prove as $A_{\L}^{1/2} \ge 0$ always. For $r < r_0$, we have $\| T \| < 1$, and so $I - T$ is invertible, moreover $\| (I - T)^{-1} \| \le (1 - \| T \|)^{-1}$. It remains to notice that for any finitely supported sequence $(c_n)_{n \in \Z}$ we have
        \begin{equation*}
            A_{\G}^{1/2} \| c \|_{\ell^2(\Z)} \le \left\| \sum_{n \in \Z} c_n e^{i \g_n t} \right\| = \left\| (I - T)^{-1} \left( \sum_{n \in \Z} c_n e^{i \l_n t} \right) \right\| \le (1 - \| T \|)^{-1} \left\|  \sum_{n \in \Z} c_n e^{i \l_n t} \right\|,
        \end{equation*}
        so that
        \begin{equation*}
            A_{\L}^{1/2} \ge (1 - \| T \|) A_{\G}^{1/2} \ge A_{\G}^{1/2} - (e^{\pi L r} - 1)B^{1/2}_{\G}.
        \end{equation*}
        Since $I - T$ acts as $e^{i \g_n t} \mapsto e^{i \l_n t}, \ n \in \Z$, if $E_{\G}$ is a Riesz basis, then, by invertibility of $I - T$, $E_{\L}$ is also a Riesz basis.
    \end{proof}
    \begin{crl}
        Applying Theorem \ref{thrm: perturbation of bases} for $\G = \Z$, we obtain the second estimate in Remark \ref{rmk: Bessel constant}.
    \end{crl}

    The following lemma is a well-known result, see \cite[Section 6]{fuglede1974commuting}, that describes all sets $E$ on which exponentials with integer frequencies form a Riesz basis.

    \begin{lem} \label{lem: orth = riesz = partition}
        Let $E \subset \R$ be a bounded measurable set. The following conditions are equivalent:
        \begin{enumerate}
            \item $E_{\Z}$ is a Riesz basis in $L^2(E)$, \label{item: Riesz basis}
            \item $E_{\Z}$ is an orthogonal basis in $L^2(E)$, \label{item: Orthogonal basis}
            \item There exists a partitioning of the interval $[-\pi, \pi]$ into finitely many disjoint parts $I_{-N}, \ldots, I_N$ such that $\cup_{|j| \le N} (I_j + 2 \pi j)$ and $E$ differ by a set of measure $0$. \label{item: Partition}
        \end{enumerate}
    \end{lem}
    \begin{proof} $\eqref{item: Orthogonal basis} \implies \eqref{item: Riesz basis}$ is clear.
    
        $\eqref{item: Partition} \implies \eqref{item: Orthogonal basis}$ follows from the fact that exponentials with integer frequencies are $2 \pi$-periodic, so that the claim follows from $E_{\Z}$ being an orthogonal basis in $L^2(-\pi, \pi)$.

        Let us prove $\eqref{item: Riesz basis} \implies \eqref{item: Partition}$. 
        Let us define $E_j = \left( E \cap [-\pi + 2 \pi j, \pi + 2 \pi j) \right) - 2 \pi j, \ j \in \Z$. We claim that for any $j \ne k$ the intersection $E_j \cap E_k$ has measure $0$. Before we prove it, let us see how it allows us to arrive at the desired conclusion.
        Since $E$ is bounded, there exists $N \ge 1$ such that $E_j = \emptyset, \ |j| \ge N + 1$. For each $-N \le j \le N$, we define $I_{j} = E_{j} \setminus \cup_{k < j} E_k$. In this way, $I_j \subset [-\pi, \pi], \ |j| \le N$ are disjoint. Note that $|I_j| = |E_j|$ by the claim. Since $E_{\Z}$ is a Riesz basis in $L^2(E)$, by Landau's theorem \cite{landau1967necessary}, $|E| = \sum_{|j| \le N} |E_j| = 2 \pi$. This means that $\sum_{|j| \le N} |I_j| = 2 \pi$. Hence, $[-\pi, \pi] \setminus \cup_{|j| \le N} I_j$ has measure $0$. Therefore, if we add this remainder to, e.g., $I_0$ we will reach the conclusion.

        Let us return to the claim that $E_j \cap E_k$ has measure $0$ for any $j \ne k$. Suppose, to contradiction, that there exist $j \ne k$ such that $E_j \cap E_k$ is a set of positive measure.
        Since $E_{\Z}$ is a Riesz basis, for an arbitrary function $f \in L^2(E)$, there is a Fourier series
        \begin{equation*}
            \sum_{n \in \Z} c_n e^{int}
        \end{equation*}
        that converges to $f$ in $L^2(E)$. Moreover, $\|c\|_{\ell^2} \asymp \|f\|_{L^2(E)}$. Let us take $f(t)$ to be the characteristic function of the set $\left( E_j \cap E_k \right) + 2 \pi j \subset E$. This means, in particular, 
        \begin{equation*}
            \sum_{|n| \le M} c_n e^{int} \to 1
        \end{equation*}
        in $L^2(E_j \cap E_k + 2 \pi j)$ and
        \begin{equation*}
            \sum_{|n| \le M} c_n e^{int} \to 0
        \end{equation*}
        in $L^2(E_k + 2 \pi k)$.
        
        Since the Fourier series involves only integer frequencies, by periodicity, we obtain
        \begin{equation*}
            \sum_{|n| \le M} c_n e^{int} \to 1, \qquad \sum_{|n| \le M} c_n e^{int} \to 0
        \end{equation*}
        in $L^2(E_j \cap E_k)$ at the same time. Therefore, we arrived at a contradiction provided $E_j \cap E_k$ has positive measure.
        
    \end{proof}

    \begin{thrm} \label{thrm: rPW and rRiesz}
        If $E_\Z$ is a Riesz basis in $L^2(E)$, then for any $r < r_{\PW}$ it holds $A(r) > 0$.
    \end{thrm}
    \begin{proof}
        Suppose, for a contradiction, that for some $0 < r < r_{\PW}$ we have $A(r) = 0$. This means that there exists a sequence of perturbations $\L_N, \ N \ge 1$ with perturbations $\de^{(N)}$ with $\| \de^{(N)} \|_{\infty} \le r$ such that $A_{\L_N} \le \frac{1}{N^2}, \ N \to \infty$. By definition, this means that for each $N \ge 1$, there exists a finitely supported sequence of coefficients $c^{(N)}$ with $\| c^{(N)} \|_{\ell^2(\Z)} = 1$ such that
        \begin{equation*}
            \left\| \sum_{k \in \Z} c^{(N)}_k e^{i(k + \de^{(N)}_k)t} \right\| \le \frac{2}{N}, \quad N \ge 1.
        \end{equation*}
        Since $c^{(N)}$ is finitely supported, it means that there exists $M_N \ge 1$ such that $c^{(N)}_k = 0, \ |k| \ge M_N + 1$. Using this fact we construct a new perturbation $\L$. Put $\de_{k} = 0, \ k \le 0$. Then for the coefficients with positive indices we do the following. The perturbations $\de_1, \ldots, \de_{2M_1 + 1}$ are taken to coincide with $\de^{(1)}_{-M_1}, \ldots, \de^{(1)}_{M_1}$. The following $2M_2 + 1$ perturbations coincide with $\de^{(2)}_{-M_2}, \ldots, \de^{(2)}_{M_2}$, we do this for all $N \ge 1$. In this way, we have $\| \de \|_{\infty} \le r$, but clearly for each $N \ge 1$, there is a number $L_N$ such that $\de_{L_N + k} = \de^{(N)}_k, \ |k| \le M_N$. In particular, we can take a sequence $b^{(N)}$ whose only nonzero coefficients are defined by $b^{(N)}_{L_N + k} = c^{(N)}_k, \ |k| \le M_N$. Then, we have $\| b^{(N)} \|_{\ell^2(\Z)} = 1$ and
        \begin{equation*}
            \left\| \sum_{k \in \Z} b^{(N)}_k e^{i(k + \de_k)t} \right\| = \left\| \sum_{|k| \le M_N} c^{(N)}_k e^{i(L_N + k + \de^{(N)}_k)t} \right\| = \left\| \sum_{k \in \Z} c^{(N)}_k e^{i(k + \de^{(N)}_k)t} \right\| \le \frac{2}{N} \to 0, \quad N \to \infty,
        \end{equation*}
        which means that $A_{\L} = 0$. But $r < r_{\PW}$ implies that $E_{\L}$ is a Riesz basis, a contradiction.
    \end{proof}
    \begin{crl} \label{crl: PW = sup of positive A}
        In other words, by Theorems \ref{thrm: perturbation of bases} and \ref{thrm: rPW and rRiesz}, the Paley--Wiener constant is the radius of perturbation where $A(r)$ vanishes for the first time:
        \begin{equation*}
            r_{\PW} = \sup \left\{ r \ge 0 : A(r) > 0 \right\}.
        \end{equation*}
    \end{crl}

\section{Proof of Theorem \ref{thrm: Perturbations of Z}} \label{sect: proof of the main theorem}

    The system $E_{\Z}$ is an orthonormal basis in $L^2(E)$ by Lemma \ref{lem: orth = riesz = partition}. Moreover, throughout this proof, we keep in mind the specific geometry of the set $E$ that follows from Lemma \ref{lem: orth = riesz = partition}.

    \subsection{Lower bound} \label{subsect: lower bound}
        First, let us show that the lower bound on both the Paley--Wiener constant and $A(r)$ can be deduced from the original Kadets' proof \cite{kadets1964exact}. We present Kadets' (essentially unchanged) proof for the reader's convenience, and, more importantly, because we will need to thoroughly analyze it in later parts of the proof of Theorem \ref{thrm: Perturbations of Z}.
        \begin{thrm} \label{thrm: general Kadets}
            Suppose $| \conv S| = 2 \pi L$ and $\G \subset \R$ is such that $E_{\G}$ is an orthogonal basis in $L^2(S)$. Then, the Paley--Wiener constant $r_{\PW}$ for $\G$ is at least $\frac{1}{4L}$. Moreover,
            \begin{equation*}
                A(r) \ge 1 - \sin(2\pi L r), \quad 0 \le r \le \frac{1}{4L}.
            \end{equation*}
        \end{thrm}
        \begin{proof}
            Note that we are free to shift $S$ by any real number. Thus, without loss of generality, we can assume that $\sup S = -\inf S = \pi L$. Similarly, we can always consider $\frac{S}{L}$ with an orthogonal basis with frequencies $L \G$. Hence, it is sufficient to prove the claim for the case $L = 1$.
        
        	Let us enumerate $\G = (\g_k)_{k \in \Z}, \ \g_k < \g_{k + 1}$.
            We need to show that for any perturbation $(\de_k)_{k \in \Z}$ such that $\sup_{k \in \Z} |\de_k| = r < \frac{1}{4}$, the perturbed system $E_{\L}$, $\L = (\l_k)_{k \in \Z} = (\g_k + \de_k)_{k \in \Z}$, is a Riesz basis in $L^2(S)$ and the lower Riesz constant $A_{E_{\L}}$ satisfies the estimate
            \begin{equation*}
            	A_{E_{\L}} \ge  1 - \sin(2\pi r).
            \end{equation*}

            The main tool is the following theorem:
            \begin{thrmm} \label{thrmm: basis perturbation}
                Let $(x_k)_{k \ge 1}$ be a Riesz basis in a Hilbert space $\H$ with Riesz constants $A$ and $B$. If for a system $(y_k)_{k \ge 1}$ there exists $\a < 1$ such that
                \begin{equation*}
                    \left\| \sum_{k \ge 1} c_k (x_k - y_k) \right\| \le \a \left\| \sum_{k \ge 1} c_k x_k \right\|,
                \end{equation*}
                for all finitely supported $(c_k)_{k \ge 1}$, then $(y_k)_{k \ge 1}$ is also a Riesz basis. Moreover, its Riesz constants are not worse than $A(1 - \a)^2$ and $B(1 + \a)^2$.
            \end{thrmm}

            We allow $r = 1/4$ for the rest of the calculations. Let us fix a finitely supported $c \in \ell^2(\Z)$ with $\| c \|_{\ell^2} = 1$, we estimate
            \begin{equation} \label{eq: D definition}
            	D = \left\| \sum_{k \in \Z} c_k e^{i \g_k t} - \sum_{k \in \Z} c_k e^{i \l_k t} \right\| = \left\| \sum_{k \in \Z} c_k e^{i \g_k t} (1 - e^{i \de_k t}) \right\|. 
			\end{equation}
            Let us expand the function $1 - e^{i \de t}$ into a Fourier series on $[-\pi, \pi]$ with an orthogonal system $\left\{ 1, \cos jt, \sin(j - 1/2)t, \ j \ge 1  \right\}$: 
            \begin{multline*}
                1 - e^{i \de t} = \\
                1 - \frac{\sin \pi \de}{\pi \de} + \sum_{j \ge 1} \frac{(-1)^j 2 \de \sin \pi \de}{\pi(j^2 - \de^2)} \cos jt + i \sum_{j \ge 1} \frac{(-1)^j 2 \de \cos \pi \de}{\pi \left( \left( j - \frac{1}{2} \right) ^2 - \de^2 \right)} \sin \left( j - \frac{1}{2} \right)t.
            \end{multline*}
            Substituting this expansion into \eqref{eq: D definition} and changing the order of summation, we get
            \begin{align} \label{eq: Kadets first expansion}
                D = 
                \Bigg \| \sum_{k \in \Z} & \left( 1 - \frac{\sin \pi \de_k}{\pi \de_k} \right) c_k e^{i \g_k t} \\
                +& \sum_{j \ge 1} \cos jt \sum_{k \in \Z} \frac{(-1)^j 2 \de_k \sin \pi \de_k}{\pi(j^2 - \de_k^2)} c_k e^{i \g_k t} \nonumber \\ 
                +& i \sum_{j \ge 1} \sin \left( j - \frac{1}{2} \right)t  \sum_{k \in \Z} \frac{(-1)^j 2 \de_k \cos \pi \de_k }{\pi \left( \left( j - \frac{1}{2} \right) ^2 - \de_k^2 \right)} c_k e^{i \g_k t} \Bigg \|. \nonumber
            \end{align}
            Using the triangle inequality, we estimate
            \begin{align} \label{eq: Kadets after triangle inequality}
                D \le & \left\| \sum_{k \in \Z} \left( 1 - \frac{\sin \pi \de_k}{\pi \de_k} \right) c_k e^{i \g_k t} \right\| \\ \nonumber
                +& \sum_{j \ge 1} \left\| \sum_{k \in \Z} \frac{(-1)^j 2 \de_k \sin \pi \de_k}{\pi(j^2 - \de_k^2)} c_k e^{i \g_k t} \right\| \\ \nonumber
                +& \sum_{j \ge 1} \left\| \sum_{k \in \Z} \frac{(-1)^j 2 \de_k \cos \pi \de_k}{\pi \left( \left( j - \frac{1}{2} \right) ^2 - \de_k^2 \right)} c_k e^{i \g_k t} \right\|.
            \end{align}
            Since $E_{\G}$ is an orthogonal system and $\| c \|_{\ell^2} = 1$, we estimate
            \begin{align*}
                D \le& \sup_{k \in \Z} \left| 1 - \frac{\sin \pi \de_k}{\pi \de_k} \right| \\
                +& \sum_{j \ge 1} \sup_{k \in \Z} \left| \frac{(-1)^j 2 \de_k \sin \pi \de_k}{\pi(j^2 - \de_k^2)} \right| \\
                +& \sum_{j \ge 1} \sup_{k \in \Z} \left| \frac{(-1)^j 2 \de_k \cos \pi \de_k}{\pi \left( \left( j - \frac{1}{2} \right) ^2 - \de_k^2 \right)} \right|.
            \end{align*}
            From $\sup_{k \in \Z} |\de_k| = r \le 1/4$, by monotonicity in $\de$, we obtain
            \begin{equation*}
                D \le 1 - \frac{\sin \pi r}{\pi r} + \sum_{j \ge 1} \frac{2 r \sin \pi r}{\pi(j^2 - r^2)} + \sum_{j \ge 1} \frac{2 r \cos \pi r}{\pi \left( \left( j - \frac{1}{2} \right) ^2 - r^2 \right)}.
            \end{equation*}
            Using the expansion for $\tan (\pi r)$ and $\cot (\pi r)$, we reduce it to
            \begin{equation} \label{eq: Kadets final}
                D \le 1 - \cos \pi r + \sin \pi r.
            \end{equation}
            We see that the conditions from Theorem \ref{thrmm: basis perturbation} are satisfied with $\a = 1 - \cos \pi r + \sin \pi r < 1$ for $r < 1/4$. Moreover, since $A_{E_{\G}} = 1$, we have $A_{E_{\L}} \ge 1 - \sin(2 \pi r)$.  
        \end{proof}
        This completes the part that involves a general estimate from below.
        \begin{rmk}
            Using this argument, similarly to Theorem \ref{thrm: perturbation of bases}, it is also possible to obtain a bound $r_{\PW} \ge r_0$ and estimates for $A_{\L}, B_{\L}$ with $\| \de \|_{\infty} \le r$ for an arbitrary Riesz basis $E_{\G}$:
            \begin{align*}
                r_0 &= \frac{1}{2 \pi L} \arcsin \left( \frac{A_{\G}^{1/2}}{B_{\G}^{1/2}} \left( 2 - \frac{A_{\G}^{1/2}}{B_{\G}^{1/2}} \right) \right), \\
                A_{\L}^{1/2} &\ge A_{\G}^{1/2} - B_{\G}^{1/2} (1 - \cos \pi L r + \sin \pi L r), \quad & 0 \le r \le \frac{1}{4L}, \\
                B_{\L}^{1/2} &\le B_{\G}^{1/2} \left( 1 - \cos \pi L r + \sin \pi L r + \frac{\sin \pi L r}{\pi L r} \right) , \quad & 0 \le r \le \frac{1}{4L}.
            \end{align*}
            These estimates are better than the ones given by Theorem \ref{thrm: perturbation of bases}, but they do not extend for $r > \frac{1}{4L}$, which makes them less convenient in certain cases.
        \end{rmk}
        Note that when $E_{\G}$ is an orthonormal basis, we obtain the first estimate in Remark \ref{rmk: Bessel constant} by iterating the estimate for $B_{\L}$ in the previous remark.
    \subsection{Case: \texorpdfstring{$L \in \Z$}{Integer L}} \label{subsect: integer L}
        In this subsection, we will show that for $L \in \Z$, for essentially the same reason as it happens on one interval, the Paley--Wiener constant $r_{PW} \le \frac{1}{4L}$.

        Without loss of generality, by shifting $E$, we can assume that $\inf E = 0$ and $\sup E = 2 \pi L$.

        We claim that the ``bad'' perturbation in this case has a very simple form. In fact, as $L = 1 \in \Z$ gives $E$ that is an interval, this is the same perturbation that achieves the worst Riesz constant in the one interval case. 
        For $0 \le r \le \frac{1}{4L}$, let us consider a set $\L_{r} = \Z_{\le -1} - r \cup \Z_{\ge 0} + r$. It is sufficient to prove
        \begin{equation*}
            A_{\L_r} \le 1 - \sin(2 \pi L r), \quad 0 \le r \le \frac{1}{4L}.
        \end{equation*}

        \subsubsection{Reduction to a Hardy space problem}
        Let us consider an expansion
        \begin{equation*}
            f(t) = \sum_{\l \in \L_r}c_{\l} e^{i \l t} = e^{i r t} \sum_{k \ge 0} a_k e^{i k  t} + e^{- i r t} e^{-it} \sum_{m \ge 0} b_m e^{- i m  t}. 
        \end{equation*}
        We take the coefficients such that $\|c\|^2_{\ell^2(\L_r)} = \| a \|^2_{\ell^2(\Z_+)} + \| b \|^2_{\ell^2(\Z_+)} = 1$.
        Our goal is to show that the square of the norm $\| f \|^2_{L^2(E)}$ of this expansion can be arbitrarily close to $1 - \sin(2 \pi L r)$. Let us introduce auxiliary functions, we put 
        \begin{equation*}
            h_+(z) = \sum_{k \ge 0} a_k z^k, \qquad h_-(z) = \sum_{m \ge 0} b_m z^m.
        \end{equation*}
        In this way, $h_+$ and $h_-$ are arbitrary $H^2(\D)$ functions with $\|h_+\|^2_{H^2} = \|a\|^2_{\ell^2}, \ \|h_-\|^2_{H^2} = \|b\|^2_{\ell^2}$, where the norm is taken with respect to the normalized Lebesgue measure on the circle $dm(z)$. Using these auxiliary functions, we can rewrite the expansion as follows:
        \begin{equation*}
            f(t) = e^{i r t} h_+(e^{it}) + e^{- i r t} e^{-it} h_-(e^{-it}).
        \end{equation*}
        The square of the norm of $f$ is, hence, equal to
        \begin{align*}
            \left\| e^{i r t} h_+(e^{it}) \right\|^2_{L^2(E)} +
            \left\| e^{- i r t} e^{-it} h_-(e^{-it}) \right\|^2_{L^2(E)} \\
            + 2 \Re \left\langle e^{i r t} h_+(e^{it}), e^{- i r t} e^{-it} h_-(e^{-it})\right\rangle_{L^2(E)},
        \end{align*}
        or, using orthogonality of $E_{\Z}$,
        \begin{equation*}
            \| f \|^2 = 1 + 2 \Re \left\langle e^{i r t} h_+(e^{it}), e^{- i r t} e^{-it} h_-(e^{-it})\right\rangle_{L^2(E)}.
        \end{equation*}
        Since we can modify $h_+$ by a unimodular constant, to show that $\| f \|^2$ can be arbitrarily close to $1 - \sin(2 \pi L r)$, it is sufficient to prove
        \begin{equation*}
            \sup_{||h_+||^2 + ||h_-||^2 = 1} 2 \left| \left\langle e^{i r t} h_+(e^{it}), e^{- i r t} e^{-it} h_-(e^{-it})\right\rangle_{L^2(E)} \right| \ge \sin (2 \pi L r).
        \end{equation*}
        Therefore, up to rescaling $h_-$ and $h_+$ by $\sqrt{2}$, it is sufficient to show
        \begin{equation*}
            \sup_{||h_+||^2 = ||h_-||^2 = 1} \left| \left\langle e^{i r t} h_+(e^{it}), e^{- i r t} e^{-it} h_-(e^{-it})\right\rangle_{L^2(E)} \right| \ge \sin (2 \pi L r).
        \end{equation*}
        Let us analyze this inner product:
        \begin{equation*}
            \left\langle e^{i r t} h_+(e^{it}), e^{- i r t} e^{-it} h_-(e^{-it}) \right\rangle_{L^2(E)} = \int_{E} e^{i 2 r t} h_+(e^{it}) \overline{h_-(e^{-it})} e^{it} \frac{dt}{2 \pi}.
        \end{equation*}
        Note that $H^2(\D) \cdot H^2(\D) = H^1(\D)$. Thus, if we define $h(z) = h_+(z)\overline{h_-(\bar z)}$, then it is sufficient to prove
        \begin{equation*}
            \sup_{||h||_{H^1} = 1} \left| \int_{E} e^{i 2 r t} h(e^{it}) e^{it} \frac{dt}{2 \pi} \right| \ge \sin (2 \pi L r).
        \end{equation*}

        \subsubsection{Solution of the Hardy space problem}
        For reasons that will become clearer in the $L \notin \Z$ parts, we will look for functions $h$ such that $h(e^{it})$ as a function on $E$ concentrates in norm to the end points $0^+$ and $2 \pi L^-$. In light of Lemma \ref{lem: orth = riesz = partition}, this simply means that the norm of $h(z)$ concentrates around the point $z = 1$. Thus, we consider
        \begin{equation*}
            h_s(z) = \frac{1}{1 - sz}, \quad 0 < s < 1,
        \end{equation*}
        and claim that
        \begin{equation*}
            \lim_{s \to 1} \left| \int_{E} e^{i 2 r t} \frac{h_s(e^{it})}{ \| h_s \|_{H^1}} e^{it} dt \right| = 2 \pi  \sin (2 \pi L r),
        \end{equation*}
        which will complete the $L \in \Z$ part. Since $\frac{h_s(e^{it})}{\| h_s \|}$ concentrates in norm to the end points, it suffices to show
        \begin{equation*}
            \lim_{s \to 1} \left| \int_0^{\e} e^{i 2 r t} \frac{h_s(e^{it})}{ \| h_s \|_{H^1}} e^{it} dt + \int_{2 \pi L - \e}^{2 \pi L} e^{i 2 r t} \frac{h_s(e^{it})}{ \| h_s \|_{H^1}} e^{it} dt \right| = 2 \pi \sin (2 \pi L r),
        \end{equation*}
        for any sufficiently small fixed $\e \in (0, l)$. If we shift $t$ by $2 \pi L$ in the second integral, we obtain
        \begin{equation*}
            \lim_{s \to 1} \left| \int_0^{\e} e^{i 2 r t} \frac{h_s(e^{it})}{ \| h_s \|_{H^1}} e^{it} dt + e^{i 4 \pi L r} \int_{-\e}^{0} e^{i 2 r t} \frac{h_s(e^{it})}{ \| h_s \|_{H^1}} e^{it} dt \right| = 2 \pi \sin (2 \pi L r).
        \end{equation*}
        For certainty, let us fix $\e$ to be smaller than $\pi/2$. Then, we can define $z^{2r}$ to be analytic in $\C \setminus (-\infty, 0]$ with value $1$ at $z = 1$. Thus, we are proving
        \begin{equation*}
            \lim_{s \to 1} \left| \int_1^{e^{i\e}} z^{2r} \frac{h_s(z)}{ \| h_s \|_{H^1}} dz + e^{i 4 \pi L r} \int_{e^{-i\e}}^{1} z^{2r} \frac{h_s(z)}{ \| h_s \|_{H^1}} dz \right| = 2 \pi \sin (2 \pi L r),
        \end{equation*}
        where we mean the functions to be integrated over the arcs with the respective endpoints. Since we integrate analytic functions, we can deform the arcs so that they become two line segments: $[1, 1/2]$ and $[1/2, e^{i \e}]$ for the first integral, and $[e^{-i\e}, 1/2]$ and $[1/2, 1]$ for the second integral. Taking into account the concentration of the integrand to the point $z = 1$, in the limit, only the integrals over the contours that approach $z = 1$ do not vanish. Therefore, we are left with 
        \begin{equation*}
            \lim_{s \to 1} \left| (e^{i 4 \pi L r} - 1) \int_{1/2}^{1} x^{2r} \frac{h_s(x)}{ \| h_s \|_{H^1}} dx \right| = 2 \pi \sin (2 \pi L r).
        \end{equation*}
        Note that the point $1/2$ was chosen arbitrarily, as any other point on $(0,1)$ would have also sufficed. Since $\frac{h_s}{\| h_s \|}$ concentrates to $z = 1$, we can get rid of $x^{2r}$ in the limit. Moreover, $|e^{i 4 \pi L r} - 1| = 2 \sin(2 \pi L r)$ for $0 \le r \le \frac{1}{4L}$. Thus, we need to prove
        \begin{equation*}
            \lim_{s \to 1} \left| 2 \int_{1/2}^{1} \frac{h_s(x)}{ \| h_s \|_{H^1}} dx \right| = 2 \pi.
        \end{equation*}
        By direct computation for $h_s(z) = \frac{1}{1 - sz}$, one obtains
        \begin{equation*}
            2 \int_{1/2}^{1} h_s(x) dx = 2 \log \frac{1}{1 - s} (1 + o(1)).
        \end{equation*}
        It remains to show that
        \begin{equation*}
            \| h_s \|_{H^1} = \frac{1}{\pi} \log \frac{1}{1 - s} (1 + o(1)),
        \end{equation*}
        so that the desired limit is indeed equal to $2 \pi$. It can be done by explicitly estimating the norm $\| h_s \|_{H^1}$. To avoid the computation, we note that
        \begin{equation*}
            \| h_s \|_{H^1} = \int_{\T} \frac{dm(z)}{|1 - s z |} = \frac{1}{\pi} \int_{0}^{\pi} \frac{dt}{\sqrt{1 + s^2 - 2s \cos t}} = \frac{2}{\pi (1 + s)} K \left( \frac{2 \sqrt{s}}{1 + s} \right), 
        \end{equation*}
        where $K(k)$ is the complete elliptic integral of the first kind
        \begin{equation*}
            K(k) = \int_{0}^{\pi/2} \frac{d \t}{\sqrt{1 - k^2 \sin^2 \t}},
        \end{equation*}
        for which the asymptotics 
        \begin{equation*}
            K(k) = \frac{1}{2} \log \frac{16}{1 - k^2} + o(1), \quad k \to 1^-
        \end{equation*}
        are well-known, see, e.g., \cite[Chapter 17, Equation 17.3.26]{abramowitz1964handbook}.
        
        In this way, we provided a class of examples of coefficients $c_{\l}, \ \l \in \L$ for which the square of the $L^2(E)$ norm of the expansion $\sum_{\l \in \L} c_{\l} e^{i \l t}$ tends to $1 - \sin(2 \pi L r)$. Therefore, 
        \begin{equation*}
            A_{\L_r} = 1 - \sin(2 \pi L r), \quad 0 \le r \le \frac{1}{4L},
        \end{equation*}
        and so
        \begin{equation*}
            A(r) = 1 - \sin(2 \pi L r), \quad 0 \le r \le \frac{1}{4L}.
        \end{equation*}
        In particular, $\L_{\frac{1}{4L}}$ is not a Riesz basis, and, hence, the Paley--Wiener constant $r_{\PW}$ is less than or equal to $\frac{1}{4L}$. Together with the opposite estimate we conclude that the Paley--Wiener constant is exactly equal to $\frac{1}{4L}$.

    \subsection{Case: \texorpdfstring{$L \notin \Z/2$}{Non-integer 2L}} \label{subsect: not halfinteger L}
        We need to prove that the Paley--Wiener constant is strictly larger than $\frac{1}{4L}$. By Corollary \ref{crl: PW = sup of positive A}, it is sufficient to prove $A \left( \frac{1}{4L} \right) > 0$. Thus, we will prove the claimed strict inequality: for any $r \in \left( 0, \frac{1}{4L} \right]$ it holds
        \begin{equation} \label{eq: worst A up to 1/4}
            A(r) = \inf \left\{ A_{\L_{\de}} : \sup_{n \in \Z} |\de_n| \le r \right\} > 1 - \sin (2 \pi L r).
        \end{equation}
        Let us fix $r \in \left( 0, \frac{1}{4L} \right]$ until the end of the proof.

        \subsubsection{Reduction to extremal perturbations}
        We claim that is enough to show positivity of this infimum for a smaller set of critical perturbations:
        \begin{prop} \label{prop: <1/4 to 1/4}
            If 
            \begin{equation} \label{eq: worst A for +- 1/4}
                \inf \left\{ A_{\L} : |\de_n| = r, \ n \in \Z \right\} > 1 - \sin (2 \pi L r),
            \end{equation}
            then $A \left( r \right) > 1 - \sin (2 \pi L r)$.
        \end{prop}
        \begin{proof}
            Suppose, for a contradiction, that \eqref{eq: worst A for +- 1/4} holds but \eqref{eq: worst A up to 1/4} does not. This means that there exist a sequence of perturbations $\L_j$, $(\de^{(j)}_k)_{k \in \Z}$ and a sequence of coefficients $(c^{(j)}_k)_{k \in \Z}$ for $j \ge 1$ such that $\| c^{(j)} \|_{\ell^2} = 1$ and
            \begin{equation*}
                \left\| \sum_{k \in \Z} c^{(j)}_k e^{i (k + \de^{(j)}_k )t}  \right\|^2_{L^2(E)} \to 1 - \sin (2 \pi L r), \quad j \to \infty.
            \end{equation*}
            The idea is that for large $j \ge 1$, the coefficients $c^{(j)}_k$ have to concentrate in $\ell^2$ to exponentials where $|\de^{(j)}_k |$ is close to $r$, which should be impossible.

            Let us fix an arbitrary $\e \in (0, r)$. We will show that
            \begin{equation} \label{eq: portion of c}
                \sum_{\substack{k \in \Z \\ |\de^{(j)}_k| < r - \e}} |c^{(j)}_k|^2 \to 0, \quad j \to \infty.
            \end{equation}
            To this end, let us analyze the proof of Theorem \ref{thrm: general Kadets}. By shifting if necessary, we assume that $\sup E = - \inf E = \pi L$. Theorem \ref{thrm: general Kadets} applies to $S = \frac{E}{L}$ and $\G = L\Z$. We obtain
            \begin{equation*}
                \left\| \sum_{k \in \Z} c^{(j)}_k e^{i (Lk + L\de^{(j)}_k )t}  \right\|^2_{L^2 \left(S \right)} \to 1 - \sin (2 \pi L r), \quad j \to \infty,    
            \end{equation*}
            or, equivalently,
            \begin{equation*}
                \left\| \sum_{k \in \Z} c^{(j)}_k e^{i (Lk + L\de^{(j)}_k )t}  \right\|_{L^2 \left(S \right)} \to \cos (\pi L r) - \sin (\pi L r), \quad j \to \infty.
            \end{equation*}
            Therefore, since $D \le 1 - \cos (\pi L r) + \sin (\pi L r) $, by triangle inequality, 
            \begin{equation*}
                D = \left\| \sum_{k \in \Z} c^{(j)}_k e^{iLkt} \left(  e^{iL \de^{(j)}_k t} - 1 \right) \right\|_{L^2(S)} \to 1 - \cos (\pi L r) + \sin (\pi L r), \quad j \to \infty,
            \end{equation*}
            since $\| c^{(j)} \|_{\ell^2} = 1$. If we leave the first term in \eqref{eq: Kadets after triangle inequality} without estimating it, then instead of \eqref{eq: Kadets final}, we arrive at
            \begin{align*}
                D - (1 - \cos (\pi L r) + \sin (\pi L r)) \\
                &\le \left\| \sum_{k \in \Z} \left( 1 - \frac{\sin \pi L\de^{(j)}_k}{\pi L\de^{(j)}_k} \right) c^{(j)}_k e^{i L k t} \right\|_{L^2(S)} - \left( 1 - \frac{\sin ( \pi L r )}{\pi L r} \right) \\
                & \le 0.
            \end{align*}
            Since $D \to 1 - \cos (\pi L r) + \sin (\pi L r), \ j \to \infty$, we conclude
            \begin{equation*}
                \left\| \sum_{k \in \Z} \left( 1 - \frac{\sin \pi L\de^{(j)}_k}{\pi L\de^{(j)}_k} \right) c^{(j)}_k e^{i L k t} \right\|_{L^2(S)} \to 1 - \frac{\sin ( \pi L r )}{\pi L r}, \quad j \to \infty.
            \end{equation*}
            This is equivalent to
            \begin{equation} \label{eq: portion of c contr}
                \lim_{j \to \infty} \sum_{k \in \Z} \left( 1 - \frac{\sin \pi L\de^{(j)}_k}{\pi L\de^{(j)}_k} \right)^2 |c^{(j)}_k|^2 = \left( 1 - \frac{\sin ( \pi L r )}{\pi L r} \right)^2.
            \end{equation}
            If, in contradiction to \eqref{eq: portion of c}, there are arbitrarily large $j$ for which the weight
            \begin{equation*}
                \sum_{\substack{k \in \Z \\ |\de^{(j)}_k| < r - \e} } |c^{(j)}_k|^2 
            \end{equation*}
            stays uniformly positive, then the limit \eqref{eq: portion of c contr} must be strictly less than $\left( 1 - \frac{\sin ( \pi L r )}{\pi L r} \right)^2$. Therefore, \eqref{eq: portion of c} must hold for any $\e \in (0, r)$.

            Let us return to the original claim. Since we know a bound on $B_{\L}$ from Theorem \ref{thrm: perturbation of bases}, it follows, by triangle inequality, that for any small $\e > 0$
            \begin{equation*}
                \left\| \sum_{\substack{k \in \Z \\ |\de^{(j)}_k| \ge r - \e} } c^{(j)}_k e^{i (k + \de^{(j)}_k )t} \right\|^2_{L^2(E)} \to 1 - \sin (2 \pi L r), \quad j \to \infty.
            \end{equation*}
            By \eqref{eq: portion of c}, for $j \to \infty$, we can renormalize this part of $c^{(j)}_k$ to obtain linear combinations with norm squared tending to $1 - \sin (2 \pi L r)$ that only use frequencies with large perturbations $|\de^{(j)}_k| \ge r - \e$. In particular, if in each $\L_j$ we replace each small perturbation $|\de^{(j)}_k| < r - \e$ by, e.g., $r$, we will still have $A_{\L_j} \to 1 - \sin (2 \pi L r)$. 
            This means that for any $\e > 0$
            \begin{equation} \label{eq: bad A close to extremal}
                \inf \left\{ A_{\L} : r - \e \le  |\de_n| \le r, \ n \in \Z \right\} = 1 - \sin (2 \pi L r).
            \end{equation}

            Since $r \le \frac{1}{4L}$, by Theorem \ref{thrm: perturbation of bases} applied for $\G = \Z$, we obtain
            \begin{equation*}
                \sup \{ B_{\L} : |\de_n| \le r, \ n \in \Z \} \le e^{2 \pi L r} \le e^{\pi/2}. 
            \end{equation*}
            Then \eqref{eq: worst A for +- 1/4}, again by Theorem \ref{thrm: perturbation of bases} now applied for each specific sequence $\L$ with $|\de_n| = r, \ n \in \Z$, provides us with a universal $\tilde \e > 0$ such that 
            \begin{equation*}
                \inf \left\{ A_{\L} : r - \tilde \e \le  |\de_n| \le r + \tilde \e, \ n \in \Z \right\} > 1 - \sin (2 \pi L r).
            \end{equation*}
            Choosing, for example, $\e = \tilde \e /2$ in \eqref{eq: bad A close to extremal}, we arrive at a contradiction.
        \end{proof}

        \subsubsection{Positivity of the lower Riesz constant for extremal perturbations}
        In light of Proposition \ref{prop: <1/4 to 1/4}, to finish the proof of the $L \notin \Z/2$ case, it is sufficient to show that the following proposition holds.

        \begin{prop}
            \begin{equation*}
                \inf \left\{ A_{\L} : |\de_n| = r, \ n \in \Z \right\} > 1 - \sin (2 \pi L r).
            \end{equation*}    
        \end{prop}
        \begin{proof}
            The perturbations over which we take the infimum have a very simple form. We simply partition $\Z$ into two disjoint sets $Z_+ \subset \Z$ and $Z_- = \Z \setminus Z_+$ and take 
            \begin{equation*}
                \l_n =
                \begin{cases}
                    n + r, & n \in Z_+, \\
                    n - r, & n \in Z_-.
                \end{cases}
            \end{equation*}

            Suppose, for a contradiction, that there is a sequence of such perturbations $\L_j$ that have $A_{\L_j} \to 1 - \sin (2 \pi L r), \ j \to \infty$. This means that there are sequences $Z^{(j)}_+ \subset \Z$, $Z^{(j)}_- = \Z \setminus Z^{(j)}_+$ and $c^{(j)} \in \ell^2(\Z)$ with $\| c^{(j)} \|_{\ell^2} = 1$ for $j \ge 1$ such that
            \begin{equation*}
                \left\| \sum_{k \in \Z} c^{(j)}_k e^{i \l^{(j)}_k t} \right\|^2_{L^2(E)} \to 1 - \sin (2 \pi L r), \quad j \to \infty.
            \end{equation*}
            Similarly to the case $L \in \Z$, we expand
            \begin{align*}
                \left\| \sum_{k \in \Z} c^{(j)}_k e^{i \l^{(j)}_k t} \right\|^2  
                &= \left\| e^{i rt} \sum_{k \in Z^{(j)}_+} c^{(j)}_k e^{i k t} + e^{-i rt} \sum_{k \in Z^{(j)}_-} c^{(j)}_k e^{i k t} \right\|^2 \\
                &= \left\| e^{i rt} \sum_{k \in Z^{(j)}_+} c^{(j)}_k e^{i k t} \right\|^2 + \left\| e^{-i rt} \sum_{k \in Z^{(j)}_-} c^{(j)}_k e^{i k t} \right\|^2 \\  
                &+ 2 \Re \left\langle e^{i rt} \sum_{k \in Z^{(j)}_+} c^{(j)}_k e^{i k t} , e^{-i rt} \sum_{k \in Z^{(j)}_-} c^{(j)}_k e^{i k t}  \right\rangle \\
                &= 1 + 2 \Re \left\langle e^{i rt} \sum_{k \in Z^{(j)}_+} c^{(j)}_k e^{i k t}, e^{-i rt} \sum_{k \in Z^{(j)}_-} c^{(j)}_k e^{i k t}  \right\rangle.
            \end{align*}
        Put
        \begin{equation*}
            f_+^{(j)}(z) = \sum_{k \in Z^{(j)}_+} c^{(j)}_k z^k, \qquad f_-^{(j)}(z) = \sum_{k \in Z^{(j)}_-} c^{(j)}_k z^k, 
        \end{equation*}
        so that $f^{(j)}_{\pm} \in L^2(\T)$ with $f^{(j)}_{+} \perp f^{(j)}_{-}$. Using these functions, we obtain
        \begin{equation*}
            \left\| \sum_{k \in \Z} c^{(j)}_k e^{i \l^{(j)}_k t} \right\|^2_{L^2(E)} = 1 + 2 \Re \left\langle e^{i rt} f_+^{(j)}(e^{it}), e^{-i rt} f_-^{(j)}(e^{it})  \right\rangle_{L^2(E)} \to 1 - \sin (2 \pi L r), \quad j \to \infty,   
        \end{equation*}
        where $\| f_+^{(j)} \|^2 + \| f_-^{(j)} \|^2 = 1$. Thus, we obtain
        \begin{equation} \label{eq: noninteger limit condition}
            2 \Re \int_{E} e^{i 2rt} f_+^{(j)}(e^{it}) \overline{f_-^{(j)}(e^{it})} \frac{dt}{2 \pi} \to -\sin (2 \pi L r), \quad j \to \infty.    
        \end{equation}

        \subsubsection{Analysis of extremal functions: Part 1}
        Now, let us again analyze the proof of Theorem \ref{thrm: general Kadets} to understand the necessary properties of $f^{(j)}_{\pm}$. We still assume that $\sup E = - \inf E = \pi L$, we put $S = \frac{E}{L}$. Similarly to the proof of Proposition \ref{prop: <1/4 to 1/4}, we obtain
        \begin{equation*}
            D = \left\| \sum_{k \in \Z} c^{(j)}_k e^{iLkt} (e^{i L \de^{(j)}_k t} - 1) \right\|_{L^2(S)} \to 1 - \cos (\pi L r) + \sin (\pi L r) , \quad j \to \infty.
        \end{equation*}
        Let us look at \eqref{eq: Kadets first expansion}. For our $\de_k^{(j)} = \pm r$, after scaling by $L$, we obtain
        \begin{align*} 
            D \le 
            \Bigg \| \sum_{k \in \Z} & \left( 1 - \frac{\sin \pi L r}{\pi L r} \right) c^{(j)}_k e^{i L k t} \\
            &+ \sum_{n \ge 1} \cos nt \sum_{k \in \Z} \frac{(-1)^n 2 L r \sin \pi L r}{\pi(n^2 - (Lr)^2)} c^{(j)}_k e^{i L k t} \nonumber \\ 
            &+i \sum_{n \ge 1} \sin \left( n - \frac{1}{2} \right)t \sum_{k \in \Z} \frac{(-1)^n 2 L \de^{(j)}_k \cos \pi L r}{\pi \left( \left( n - \frac{1}{2} \right) ^2 - (L r)^2 \right)} c^{(j)}_k e^{i L k t} \Bigg \|_{L^2(S)}. \nonumber
        \end{align*}    
        We estimate in the same fashion as in the proof of Theorem \ref{thrm: general Kadets} except that we take more care of the terms for $n = 1$:
        \begin{align*}
            & D - (1 - \cos \pi Lr + \sin \pi Lr) \\
            &\le - \frac{2 L r \sin \pi L r}{\pi(1 - (Lr)^2)} \left( 1 - \left\| \cos t \sum_{k \in \Z} c^{(j)}_k e^{i L k t} \right\|_{L^2(S)} \right) \\
            &-  \frac{2 L r\cos \pi L r}{\pi((1/2)^2 - (Lr)^2)} \left( 1 - \left\| \sin \frac t 2 \left( \sum_{k \in Z^{(j)}_+} c^{(j)}_k e^{i L k t} - \sum_{k \in Z^{(j)}_-} c^{(j)}_k e^{i L k t} \right) \right\|_{L^2(S)} \right) \le 0.
        \end{align*}
        Since $D \to 1 - \cos \pi Lr + \sin \pi Lr, \ j \to \infty$, we must have
        \begin{align} 
            \left\| \cos t \sum_{k \in \Z} c^{(j)}_k e^{i L k t} \right\|^2_{L^2(S)} \to 1, \quad j \to \infty, \label{eq: norm cos n = 1} \\
            \left\| \sin \frac t 2 \left( \sum_{k \in Z^{(j)}_+} c^{(j)}_k e^{i L k t} - \sum_{k \in Z^{(j)}_-} c^{(j)}_k e^{i L k t} \right) \right\|^2_{L^2(S)} \to 1, \quad j \to \infty. \label{eq: norm sin n = 1}
        \end{align}
        Rescaling back to $E = LS$, we get
        \begin{align*}
            \left\| \cos \frac t L \sum_{k \in \Z} c^{(j)}_k e^{i k t} \right\|^2_{L^2(E)} \to 1, \quad j \to \infty, \\
            \left\| \sin \frac t {2L} \left( \sum_{k \in Z^{(j)}_+} c^{(j)}_k e^{i k t} - \sum_{k \in Z^{(j)}_-} c^{(j)}_k e^{i k t} \right) \right\|^2_{L^2(E)} \to 1, \quad j \to \infty.
        \end{align*}
        In other words, we must have
        \begin{align*}
            \int_E \left| \cos \frac t L \right|^2  \left| \sum_{k \in \Z} c^{(j)}_k e^{i k t} \right|^2 \frac{dt}{2 \pi} \to 1, \quad j \to \infty, \\
            \int_E \left| \sin \frac t {2L} \right|^2  \left| \sum_{k \in Z^{(j)}_+} c^{(j)}_k e^{i k t} - \sum_{k \in Z^{(j)}_-} c^{(j)}_k e^{i k t} \right|^2 \frac{dt}{2 \pi} \to 1, \quad j \to \infty.
        \end{align*}
        Equivalently,
        \begin{align*}
            \int_E \left( 1 - \left| \cos \frac t L \right|^2 \right)  \left| \sum_{k \in \Z} c^{(j)}_k e^{i k t} \right|^2 \frac{dt}{2 \pi}  \to 0, \quad j \to \infty, \\
            \int_E \left( 1 -  \left| \sin \frac t {2L} \right|^2 \right) \left| \sum_{k \in Z^{(j)}_+} c^{(j)}_k e^{i k t} - \sum_{k \in Z^{(j)}_-} c^{(j)}_k e^{i k t} \right|^2 \frac{dt}{2 \pi}  \to 0, \quad j \to \infty.
        \end{align*}
        Finally, recalling the definitions of $f^{(j)}_{\pm}$, we obtain
        \begin{align*}
            \int_E \left( 1 - \left| \cos \frac t L \right|^2 \right)  \left| f^{(j)}_+(e^{it}) + f^{(j)}_-(e^{it})  \right|^2 \frac{dt}{2 \pi}  \to 0, \quad j \to \infty, \\
            \int_E \left( 1 -  \left| \sin \frac t {2L} \right|^2 \right) \left| f^{(j)}_+(e^{it}) - f^{(j)}_-(e^{it}) \right|^2 \frac{dt}{2 \pi}  \to 0, \quad j \to \infty.
        \end{align*}    
        Since $\left| \sin \frac t {2L} \right|$ is uniformly less than $1$ for $|t|$ bounded away from $\pi L$, the functions $f^{(j)}_+(e^{it}) - f^{(j)}_-(e^{it})$ must concentrate in norm to the end points $-\pi L^+$ and $\pi L^-$. Similarly, $\left| \cos \frac t L \right|$ is uniformly less than $1$ for $|t|$ bounded away from $0$ and $\pi L$, so that $f^{(j)}_+(e^{it}) + f^{(j)}_-(e^{it})$ must concentrate in norm to the end points $-\pi L^+$ and $\pi L^-$ and to $0$.

        \subsubsection{Analysis of extremal functions: Part 2}
        Next, we will do some extra analysis to exclude concentration at $0$, so that we could simply say that $f^{(j)}_{\pm}(e^{it})$ both concentrate in norm to $-\pi L^+$ and $\pi L^-$. In particular, this sheds light on our choice of functions $h_s$ back in the case $L \in \Z$.

        Note that by orthogonality $f^{(j)}_{+} \perp f^{(j)}_{-}$, we have
        \begin{equation*}
            \int_{E} e^{i 2r t} f_+^{(j)}(e^{it}) \overline{f_-^{(j)}(e^{it})} \frac{dt}{2 \pi} = \int_{E} \left( e^{i 2r t} - a \right) f_+^{(j)}(e^{it}) \overline{f_-^{(j)}(e^{it})} \frac{dt}{2 \pi},   
        \end{equation*}
        for any $a \in \C$. Taking $a = \cos (2 \pi L r)$ and using Cauchy-Schwarz, we obtain
        \begin{align*}
            2 & \left| \Re \int_{E} e^{i 2r t} f_+^{(j)}(e^{it}) \overline{f_-^{(j)}(e^{it})} \frac{dt}{2 \pi} \right| 
            \le 2 \sup_{|t| \le \pi L} |e^{i2rt} - \cos(2 \pi L r)| \int_{E} \left| f_+^{(j)}(e^{it}) f_-^{(j)}(e^{it}) \right| \frac{dt}{2 \pi} \\
            & \le 2 \sin 2 \pi L r \| f_+^{(j)} \| \| f_-^{(j)} \| = \sin 2 \pi L r \left ( 1 - (\| f_+^{(j)} \| - \| f_-^{(j)} \|)^2 \right).  
        \end{align*}
        Then \eqref{eq: noninteger limit condition} implies $\| f_+^{(j)} \| - \| f_-^{(j)} \| \to 0, \ j \to \infty$. Therefore, after appropriately renormalizing coefficients $c^{(j)}_k$, we can assume that
        \begin{equation*}
            \sum_{k \in Z^{(j)}_+} |c^{(j)}_k|^2 = \sum_{k \in Z^{(j)}_-} |c^{(j)}_k|^2 = \frac12, \quad j \ge 1,
        \end{equation*}
        in other words $\| f_+^{(j)} \| = \| f_-^{(j)} \| = 1/ \sqrt{2}$.

        The fact that $D \to 1 - \cos \pi Lr + \sin \pi Lr$ implies that all triangle inequalities from \eqref{eq: Kadets first expansion} to \eqref{eq: Kadets after triangle inequality} become almost equalities. It is enough to focus on the same terms with $n = 1$ that we just studied. Let us denote
        \begin{equation*}
            C_1 = \frac{2 L r \sin \pi L r}{\pi(1 - (Lr)^2)} > 0, \qquad 
            C_2 = \frac{2 L r\cos \pi L r}{\pi((1/2)^2 - (Lr)^2)} > 0.
        \end{equation*}
        Since $D \to 1 - \cos \pi Lr + \sin \pi Lr$, we obtain
        \begin{align*}
            & \left\| - C_1 \cos t \sum_{k \in \Z} c^{(j)}_k e^{i L k t} - C_2 i \sin \frac t 2 \left( \sum_{k \in Z^{(j)}_+} c^{(j)}_k e^{i L k t} - \sum_{k \in Z^{(j)}_-} c^{(j)}_k e^{i L k t} \right) \right\| \\
            & - C_1 \left\| \cos t \sum_{k \in \Z} c^{(j)}_k e^{i L k t} \right\| - C_2 \left\| \sin \frac t 2 \left( \sum_{k \in Z^{(j)}_+} c^{(j)}_k e^{i L k t} - \sum_{k \in Z^{(j)}_-} c^{(j)}_k e^{i L k t} \right) \right\| \to 0.
        \end{align*}
        Taking into account \eqref{eq: norm cos n = 1} and \eqref{eq: norm sin n = 1}, we get
        \begin{equation*}
            \left\| \cos t \sum_{k \in \Z} c^{(j)}_k e^{i L k t} - i \sin \frac t 2 \left( \sum_{k \in Z^{(j)}_+} c^{(j)}_k e^{i L k t} - \sum_{k \in Z^{(j)}_-} c^{(j)}_k e^{i L k t} \right) \right\| \to 0.
        \end{equation*}
        Rescaling back to $E$, we obtain
        \begin{equation*}
            \left\| \cos \frac t L \left( f^{(j)}_+(e^{it}) + f^{(j)}_-(e^{it}) \right) - i \sin \frac{t}{2L} \left( f^{(j)}_+(e^{it}) - f^{(j)}_-(e^{it}) \right) \right\|_{L^2(E)} \to 0.
        \end{equation*}
        The right function concentrates in norm to $-\pi L^+$ and $\pi L^-$, and so must the left function. We conclude that, as claimed, $f^{(j)}_+(e^{it}) \pm f^{(j)}_-(e^{it})$, and so $f^{(j)}_{\pm}(e^{it})$, concentrate in norm to $-\pi L^+$ and $\pi L^-$. That is, for any $\e \in (0, \pi L)$
        \begin{equation} \label{eq: norm concentration}
            \int_{E \cap [-\pi L + \e, \pi L - \e]} |f^{(j)}_{\pm}(e^{it})|^2 \frac{dt}{2 \pi} \to 0, \quad j \to \infty.
        \end{equation}

        \subsubsection{Contradiction}
        We finally understand the functions $f^{(j)}_{\pm}$ sufficiently well to proceed with the proof. The idea is that this concentration to the end points cannot coexist with the required limit condition \eqref{eq: noninteger limit condition}:
        \begin{equation*} 
            2 \Re \int_{E} e^{i 2r t} f_+^{(j)}(e^{it}) \overline{f_-^{(j)}(e^{it})} \frac{dt}{2 \pi} \to - \sin 2 \pi Lr, \quad j \to \infty.    
        \end{equation*}
        Put
        \begin{equation*}
            d \mu_j(z) = 2 f_+^{(j)}(z) \overline{f_-^{(j)}(z)} dm(z).
        \end{equation*}
        Then condition \eqref{eq: noninteger limit condition} can be written as
        \begin{equation} \label{eq: noninteger limit condition with measure}
            \Re \int_E e^{i 2r t } d \mu_j (e^{it}) \to - \sin 2 \pi Lr, \quad j \to \infty.
        \end{equation}
        Since $\| f^{(j)}_{\pm} \|^2 = 1/2$, we have $\| d \mu_j \|_{C(\T)^*} \le 1$. Hence, by passing to a subsequence, we can assume that $\mu_j \xrightarrow{w^*} \mu$ for some measure $\mu \in C(\T)^*$ with $\| \mu \| \le 1$. 
        Let us denote $e^{i \pi L}$ by $\z \in \T$. Then $e^{- i \pi L} = \bar \z \ne \z$ since $L \notin \Z$.
        From the concentration of norms \eqref{eq: norm concentration}, it follows that $\mu = \a \de_{\z} + \b \de_{\bar \z}$ for some $\a, \b \in \C$. Moreover, since $f^{(j)}_+ \perp f^{(j)}_-, \ j \ge 1$, we have $\int_{\T} d \mu_j(z) = 0, \ j \ge 1$. This implies $\int_{\T} d \mu (z) = 0$. Therefore, $\b = - \a$, and so $\mu(z) = \a (\de_{\z} - \de_{\bar \z})$. 
        We claim that $\mu$ is also orthogonal to $z$
        \begin{prop} \label{prop: mu orth z}
            It holds
            \begin{equation}
                \int_{\T} z d \mu(z) = 0.    
            \end{equation} 
        \end{prop}
        Before proving the proposition itself, let us show how it leads to a contradiction. First, it implies that $\a (\z - \bar \z) = 0$, which means that $\a = 0$. Thus, $\mu_j \xrightarrow{w^*} 0$. Since $[- \pi L, - \pi L + l]$ and $[\pi L - l, \pi L]$ belong to $E$, we can take a smooth function $\f(z)$ on $\T$ that satisfies $\f(e^{it}) = e^{i 2r t}$ for $t \in [- \pi L, - \pi L + l] \cup [\pi L - l, \pi L]$. For such a function, by norm concentration \eqref{eq: norm concentration}, 
        \begin{equation*}
            \lim_{j \to \infty} \int_{E} e^{i 2r t} d \mu_j(e^{it}) = \lim_{j \to \infty} \int_{\T} \f(z) d \mu_j(z) = 0.
        \end{equation*}
        We conclude
        \begin{equation*}
            \int_E e^{i 2r t} d \mu_j (e^{it}) \to 0, \quad j \to \infty,
        \end{equation*}
        in contradiction to \eqref{eq: noninteger limit condition with measure}.
    \end{proof}

        \subsubsection{Proof of Proposition \ref{prop: mu orth z}}
        \begin{proof}
            The main idea is that there are too many constraints on the functions $f^{(j)}_{\pm}$. They have to have nonintersecting spectra but also concentrate in norm to $\z^{\pm1}$. First, let us express norm concentration to $\z^{\pm1}$ in a different way. By \eqref{eq: norm concentration},
            \begin{equation} \label{eq: norm concentration by polynom}
                \| (z - \z)(z - \bar \z) f^{(j)}_{\pm}(z) \|_{L^2(\T)} \to 0, \quad j \to \infty.    
            \end{equation}
            Note that
            \begin{equation*}
                (z - \z)(z - \bar \z) = z^2 - (\z + \bar \z) z + 1,
            \end{equation*}
            where $q = \z + \bar \z = 2 \cos (\pi L) \ne 0$, since $L \notin \Z/2$. To proceed with the following expansions let us introduce a convenient notation
            \begin{equation*}
                a^{(j)}_k = 
                \begin{cases}
                    c^{(j)}_k, & k \in Z^{(j)}_+, \\
                    0, & k \in Z^{(j)}_-,
                \end{cases}
                \qquad
                b^{(j)}_k = 
                \begin{cases}
                    0, & k \in Z^{(j)}_+ \\
                    c^{(j)}_k, & k \in Z^{(j)}_-.
                \end{cases}
            \end{equation*}
            In this way
            \begin{align*}
                f^{(j)}_+(z) = \sum_{k \in \Z} a^{(j)}_k z^k, \qquad f^{(j)}_-(z) = \sum_{k \in \Z} b^{(j)}_k z^k.
            \end{align*}
            Let us expand $(z - \z)(z - \bar \z) f^{(j)}_{\pm}(z)$ in terms of Fourier coefficients, we obtain
            \begin{align*}
                (z - \z)(z - \bar \z) f^{(j)}_{+}(z) &= \sum_{k \in \Z} (a^{(j)}_{k - 2} - q a^{(j)}_{k - 1} + a^{(j)}_{k }) z^{k}, \\
                (z - \z)(z - \bar \z) f^{(j)}_{-}(z) &= \sum_{k \in \Z} (b^{(j)}_{k - 2} - q b^{(j)}_{k - 1} + b^{(j)}_{k }) z^{k}.
            \end{align*}
            In this way, condition \eqref{eq: norm concentration by polynom} becomes
            \begin{align}
                \| a^{(j)}_{k - 2} - q a^{(j)}_{k - 1} + a^{(j)}_{k } \|^2_{\ell^2} &\to 0, \quad j \to \infty, \label{eq: shifted a to 0} \\
                \| b^{(j)}_{k - 2} - q b^{(j)}_{k - 1} + b^{(j)}_{k } \|^2_{\ell^2} &\to 0, \quad j \to \infty. \label{eq: shifted b to 0}
            \end{align}
            
            To prove that $\int_{\T} z d \mu(z) = 0$ it is sufficient to show $\int_{\T} z d \mu_j(z) \to 0, \ j \to \infty$. Since
            \begin{equation*}
                \int_{\T} z d \mu_j(z) = 2 \int_{\T} z f_+^{(j)}(z) \overline{f_-^{(j)}(z)} dm(z) = 2 \sum_{k \in \Z} a^{(j)}_{k - 1} \overline{b^{(j)}_{k }},
            \end{equation*}
            it is sufficient to prove
            \begin{equation*}
                S_j = \sum_{k \in \Z} \left| a^{(j)}_{k - 1} b^{(j)}_{k } \right| \to 0, \quad j \to \infty.
            \end{equation*}
            Let us decompose the sum into two: $S_j = S_j^+ + S_j^-$, where
            \begin{equation*}
                S_j^+ = \sum_{k - 2 \in Z^{(j)}_+} \left| a^{(j)}_{k - 1} b^{(j)}_{k } \right|, \qquad S_j^- = \sum_{k - 2 \in Z^{(j)}_-} \left| a^{(j)}_{k - 1} b^{(j)}_{k } \right|.
            \end{equation*}
            
            First, we show that $S^+_j \to 0, \ j \to \infty$. For $k - 2 \in Z^{(j)}_+$, $b^{(j)}_{k - 2} = 0$. Notice that we can also sum only over $k - 1 \in Z^{(j)}_+$, since otherwise $a^{(j)}_{k - 1} = 0$, and if $k - 1 \in Z^{(j)}_+$, then $b^{(j)}_{k - 1} = 0$. Therefore
            \begin{equation*}
                S^+_j = \sum_{k - 2 \in Z^{(j)}_+} \left| a^{(j)}_{k - 1} \left( b^{(j)}_{k - 2} - q b^{(j)}_{k - 1} + b^{(j)}_{k } \right) \right|,
            \end{equation*}
            and so, since $\| a^{(j)} \|^2 = 1/2$, \eqref{eq: shifted b to 0} implies $S^+_j \to 0, \ j \to \infty$. 

            We similarly argue that $S^-_j \to 0, \ j \to \infty$. For $k - 2 \in Z^{(j)}_-$, $a^{(j)}_{k - 2} = 0$. We can sum only over $k \in Z^{(j)}_-$, since otherwise $b^{(j)}_{k} = 0$. If $k \in Z^{(j)}_-$, then $a^{(j)}_{k} = 0$. In conclusion 
            \begin{equation*}
                S^-_j = \frac{1}{|q|} \sum_{k - 2 \in Z^{(j)}_-} \left|  \left( a^{(j)}_{k - 2} - q a^{(j)}_{k - 1} + a^{(j)}_{k}\right)  b^{(j)}_{k } \right|,
            \end{equation*}
            and hence, since $\| b^{(j)} \|^2 = 1/2$, \eqref{eq: shifted a to 0} implies $S^-_j \to 0, \ j \to \infty$. This completes the proof of the proposition. Notice that for $S^-_j$ we crucially used the fact that $q \ne 0$ that corresponds to $L \notin \Z/2$.
        \end{proof}
        
    \subsection{Case: \texorpdfstring{$L - 1/2 \in \Z$}{Half-integer L}} \label{subsect: halfinteger L}
        In this section, without loss of generality, we assume that $\inf E = 0$ and $\sup E = 2 \pi L$.

        \subsubsection{Preliminary ideas}
            Contrary to the case $L \in \Z$, here we will not be able to construct geometrically simple examples of perturbations $\L_r$ with $\| \de \|_{\infty} \le r$ satisfying  
            \begin{equation*}
                A_{\L_r} = 1 - \sin (2 \pi L r).
            \end{equation*}
            Instead, for each $0 < r \le \frac{1}{4L}$, we will construct a sequence of not too complicated perturbations $\L^{(N)}_r$ such that
            \begin{equation*}
                A_{\L^{(N)}_r} \to 1 - \sin (2 \pi L r), \quad N \to \infty.
            \end{equation*}
            That will show
            \begin{equation*}
                A(r) = 1 - \sin (2 \pi L r), \quad 0 \le r \le \frac{1}{4L},
            \end{equation*}
            and, in particular, the Paley--Wiener constant $r_{\PW} = \frac{1}{4L}$. Let us fix $0 < r \le \frac{1}{4L}$ until the end of this section.
    
            The analysis that was done for the case $L \notin \Z/2$ gives a clue that we should look for perturbations with $|\de_k| = r$ for which we will be able to find functions $f^{(N)}_{\pm}(e^{it})$ such that they concentrate in norm to the end points $0^+$ and $2\pi L^-$.
            In this case, we should expect to obtain $\mu = \frac{1}{2} (\de_1 - \de_{-1})$ as
            \begin{equation*}
                \left| \int_E e^{i 2 r t} d \mu(e^{it}) \right| = \sin (2 \pi L r).     
            \end{equation*}            
            To this end we need $\int_{\T} z d \mu(z) = 1$, and so we need to look for functions $f^{(N)}_{\pm}$ that satisfy 
            \begin{equation*}
                z^2 f^{(N)}_-(z) \approx z f^{(N)}_+(z) \approx f^{(N)}_-(z), \quad N \to \infty
            \end{equation*}
            in the sense of the limit in $L^2(\T)$.

        \subsubsection{Idea of the construction} 
            Let us express the fact that $f^{(N)}_{\pm}(e^{it})$ concentrate in norm to the end points $0^+$ and $2\pi L^-$ in terms of $f^{(N)}_{\pm}$ as functions on the circle $\T$. Denote by $\T^{\pm}$ the upper and lower semi-circles respectively. Then, we want the functions $f^{(N)}_{\pm}(z)$ to concentrate in norm to $\pm 1$ as well as
            \begin{equation*}
                \int_{\T^-} |f^{(N)}_{\pm}(z)|^2 dm(z) \to 0, \quad N \to \infty.
            \end{equation*}
            
            Let us decompose $f^{(N)}_{\pm}$ into the even/odd parts.
            \begin{equation*}
                f^{(N)}_{\pm}(z) = g^{(N)}_{\pm}(z^2) + z h^{(N)}_{\pm}(z^2).   
            \end{equation*}
            In this way, we would like $g^{(N)}_{\pm}(w)$ and $h^{(N)}_{\pm}(w)$ to concentrate to $1$. Another way to state it is $(w - 1)g^{(N)}_{\pm}(w) \approx 0 \approx (w-1) h^{(N)}_{\pm}(w)$. The fact that $z f^{(N)}_-(z) \approx f^{(N)}_+(z)$ and $z f^{(N)}_+(z) \approx f^{(N)}_-(z)$ means that
            \begin{equation*}
                h^{(N)}_+(w) \approx g^{(N)}_-(w), \qquad h^{(N)}_-(w) \approx g^{(N)}_+(w).
            \end{equation*}
            If we denote $h^{(N)}_+(w)$ and $g^{(N)}_+(w)$ by $h^{(N)}(w)$ and $g^{(N)}(w)$ respectively, then this suggests taking
            \begin{align*}
                f^{(N)}_{+}(z) &= g^{(N)}(z^2) + z h^{(N)}(z^2), \\
                f^{(N)}_{-}(z) &= h^{(N)}(z^2) + z g^{(N)}(z^2).
            \end{align*}
            Since $f^{(N)}_{\pm}$ have nonintersecting spectra, the same must hold for $g^{(N)}$ and $h^{(N)}$. The last requirement that $f^{(N)}_{\pm}(z)$ must fulfill is convergence to $0$ on the lower semi-circle, in other words
            \begin{equation*}
                g^{(N)}(e^{i2t}) + e^{it}h^{(N)}(e^{i2t}) \approx 0, \quad t \in [\pi, 2\pi),
            \end{equation*}
            equivalently,
            \begin{equation*}
                g^{(N)}(e^{is}) \approx e^{is/2}h^{(N)}(e^{is}), \quad s \in [0, 2 \pi).
            \end{equation*}
            If we manage to find appropriate $g^{(N)}$ and $h^{(N)}$, then we should be able to find perturbations $\L^{(N)}$ such that $A_{\L^{(N)}} \to 1 - \sin 2 \pi L r$.

            \subsubsection{Formal argument}
                Before we proceed to the construction of $g^{(N)}$ and $h^{(N)}$, let us formalize the requirements we have on these functions and prove that if functions satisfying such requirements exist, then we have the claimed upper bound on the lower Riesz constant.

                \begin{prop} \label{prop: g and h to A}
                    Suppose two sequences of functions $g^{(N)}$ and $h^{(N)}$ in $L^2(\T)$ satisfy the following conditions:
                    \begin{enumerate}
                        \item $\| g^{(N)} \|^2 = \| h^{(N)} \|^2 = 1/4, \ N \ge 1$, \label{cond: 1}
                        \item For each $N \ge 1$, there exists a partitioning $\Z = G_N \cup H_N, \ G_N \cap H_N = \emptyset$ such that
                        \begin{equation*}
                            g^{(N)}(w) = \sum_{m \in G_N} a^{(N)}_m w^m, \qquad h^{(N)}(w) = \sum_{m \in H_N} b^{(N)}_m w^m,    
                        \end{equation*} \label{cond: 2}
                        \item $\| e^{is} h^{(N)}(e^{is}) - h^{(N)}(e^{is}) \|_{L^2[0, 2 \pi)} \to 0, \ N \to \infty$, \label{cond: 3} 
                        \item $\| e^{is/2} h^{(N)}(e^{is}) - g^{(N)}(e^{is}) \|_{L^2[0, 2 \pi)} \to 0, \ N \to \infty$. \label{cond: 4}
                    \end{enumerate}
                    Then there exists a sequence of perturbations $\L^{(N)}$ such that $A_{\L^{(N)}} \to 1 - \sin 2 \pi L r, \ N \to \infty$. 
                    
                    Specifically, the desired perturbations are
                    \begin{equation*}
                        \de^{(N)}_k =
                        \begin{cases}
                            r, & k \in 2 G_N \cup \left( 2 H_N + 1 \right), \\ 
                            -r, & k \in \left( 2 G_N + 1 \right) \cup 2 H_N.
                        \end{cases}
                    \end{equation*}
                    The coefficients 
                    \begin{equation*}
                        c^{(N)}_k =
                        \begin{cases}
                            e^{-i \pi L r - i \pi/4} a^{(N)}_{k/2}, & k \in 2G_N, \\
                            e^{-i \pi L r - i \pi/4} b^{(N)}_{\frac{k - 1}{2}}, & k \in 2H_N + 1, \\
                            e^{i \pi L r + i \pi/4} b^{(N)}_{k/2}, & k \in 2H_N, \\
                            e^{i \pi L r + i \pi/4} a^{(N)}_{\frac{k - 1}{2}}, & k \in 2G_N + 1,
                        \end{cases}
                    \end{equation*}
                    satisfy $\| c^{(N)} \|_{\ell^2} = 1$ and
                    \begin{equation*}
                        \left\| \sum_{k \in \Z} c^{(N)}_k e^{i \left( k + \de^{(N)}_k \right) t}  \right\|_{L^2(E)}^2 \to 1 - \sin 2 \pi L r, \quad N \to \infty.
                    \end{equation*}
                \end{prop}
                \begin{proof}
                    Condition \eqref{cond: 2} guarantees that the perturbations and the coefficients are well-defined. Condition \eqref{cond: 1} implies that $\| c^{(N)} \|_{\ell^2} = 1$. If we put $Z^{(N)}_+ = 2G_N \cup 2H_N + 1$ and $Z^{(N)}_- = 2G_N + 1 \cup 2H_N$, then
                    \begin{equation*}
                        \sum_{k \in \Z} c^{(N)}_k e^{i \left( k + \de^{(N)}_k \right) t} = e^{irt} \sum_{k \in Z^{(N)}_+} c^{(N)}_k e^{i k t} + e^{-irt} \sum_{k \in Z^{(N)}_-} c^{(N)}_k e^{i k t}.
                    \end{equation*}
                    Putting $f^{(N)}_{\pm}(z) = e^{\pm i \left( \pi L r +  \pi/4 \right) } \sum_{Z^{(N)}_{\pm}} c^{(N)}_k z^k$, we obtain 
                    \begin{align*}
                        \left\| \sum_{k \in \Z} c^{(N)}_k e^{i \left( k + \de^{(N)}_k \right) t}  \right\|_{L^2(E)}^2 
                        &= \left\| e^{irt} e^{- i \pi L r - i \pi/4} f^{(N)}_{+}(e^{it}) + e^{-irt} e^{i \pi L r + i \pi/4} f^{(N)}_{-}(e^{it}) \right\|_{L^2(E)}^2 \\
                        &= 1 - 2 \Re ie^{- i 2\pi L r} \left\langle e^{irt} f^{(N)}_{+}(e^{it}), e^{-irt} f^{(N)}_{-}(e^{it}) \right\rangle_{L^2(E)}.
                    \end{align*}
                    Hence, we need to show
                    \begin{equation*}
                        2 \Re i e^{- i 2\pi L r} \int_{E} e^{i2rt} f^{(N)}_{+}(e^{it}) \overline{f^{(N)}_{-}(e^{it})} \frac{dt}{2 \pi} \to \sin 2 \pi L r, \quad N \to \infty.
                    \end{equation*}
                    Therefore, we will prove 
                    \begin{equation*}
                        2 \int_{E} e^{i2rt} f^{(N)}_{+}(e^{it}) \overline{f^{(N)}_{-}(e^{it})} \frac{dt}{2 \pi} \to \frac{1 - e^{i 4 \pi L r}}{2}, \quad N \to \infty.
                    \end{equation*}
                    
                    By definition, we have
                    \begin{align*}
                        f^{(N)}_+(z) &= g^{(N)}(z^2) + z h^{(N)}(z^2), \\
                        f^{(N)}_-(z) &= h^{(N)}(z^2) + z g^{(N)}(z^2).
                    \end{align*}
                    Let us show that $f^{(N)}_{\pm}(e^{it})$ concentrate to $0^+$ and $\pi^{-}$, i.e., for any $\e \in (0, l)$ it holds
                    \begin{equation} \label{eq: g and h make f concentrate}
                        \int_{[\e, \pi - \e] \cup [\pi, 2 \pi)} |f^{(N)}_{\pm}(e^{it})|^2 \frac{dt}{2 \pi} \to 0, \quad N \to \infty.
                    \end{equation}
                    Note that Conditions \eqref{cond: 3} and \eqref{cond: 4} imply $\| e^{is} g^{(N)}(e^{is}) - g^{(N)}(e^{is}) \|_{L^2[0, 2 \pi)} \to 0, \ N \to \infty$, hence, $h^{(N)}(w)$ and $g^{(N)}(w)$ concentrate to $w = 1$. It follows that $\| (z^2 - 1)f^{(N)}_{\pm}(z) \|_{L^2(\T)} \to 0, \ N \to \infty$. Hence, for any $\e \in (0, l)$
                    \begin{equation*}
                        \int_{[\e, \pi - \e] \cup [\pi + \e, 2 \pi - \e)} |f^{(N)}_{\pm}(e^{it})|^2 \frac{dt}{2 \pi} \to 0, \quad N \to \infty.
                    \end{equation*}
                    Thus, to show \eqref{eq: g and h make f concentrate} it remains to prove
                    \begin{equation*}
                        \int_{[\pi, 2 \pi)} |f^{(N)}_{\pm}(e^{it})|^2 \frac{dt}{2 \pi} \to 0, \quad N \to \infty.
                    \end{equation*}
                    Introducing a change of variable $t = \pi + s/2$, we need to show
                    \begin{equation*}
                        \int_{[0, 2 \pi)} |f^{(N)}_{\pm}(e^{i \pi + is/2})|^2 \frac{ds}{2 \pi} \to 0, \quad N \to \infty.
                    \end{equation*}
                    For $f^{(N)}_+$, this expands into
                    \begin{equation*}
                        \int_{[0, 2 \pi)} |g^{(N)}(e^{i s}) - e^{i s/2} h^{(N)}(e^{i s})|^2 \frac{ds}{2 \pi} \to 0, \quad N \to \infty,
                    \end{equation*}
                    which is exactly Condition \eqref{cond: 4}. For $f^{(N)}_-$, we obtain
                    \begin{equation*}
                        \int_{[0, 2 \pi)} |h^{(N)}(e^{i s}) - e^{i s/2} g^{(N)}(e^{i s})|^2 \frac{ds}{2 \pi} \to 0, \quad N \to \infty,
                    \end{equation*}
                    This is equivalent to $\| e^{is/2} g^{(N)}(e^{is}) - h^{(N)}(e^{is}) \|_{L^2[0, 2 \pi)} \to 0, \ N \to \infty$, which follows from Conditions \eqref{cond: 3} and \eqref{cond: 4}. Therefore, we demonstrated \eqref{eq: g and h make f concentrate}. 

                    Put $d \mu_N(z) = 2 f^{(N)}_{+}(z) \overline{f^{(N)}_{-}(z)} dm(z)$. We claim that $\mu_N \xrightarrow{w^*} \mu = \frac{1}{2} \left( \de_{1} - \de_{-1} \right)$. From Condition \eqref{cond: 1} it follows that $\| \mu_N \| \le 1, \ N \ge 1$. Thus, to show $w^*$ convergence, it is sufficient to show convergence on monomials:
                    \begin{equation*}
                        \lim_{N \to \infty} \int_{\T} z^{k} d \mu_N(z) = 
                        \begin{cases}
                            0, & k \in 2 \Z, \\
                            1, & k \in 2 \Z + 1.
                        \end{cases}
                    \end{equation*}
                    Since $\| z^2f^{(N)}_{\pm}(z) - f^{(N)}_{\pm}(z) \|_{L^2(\T)} \to 0, \ N \to \infty$, by induction, for any $m \in \Z$
                    \begin{equation*}
                        \lim_{N \to \infty} \int_{\T} z^{2m} d \mu_N(z) = \lim_{N \to \infty} \int_{\T} d \mu_N(z) = 0,
                    \end{equation*}
                    since $f^{(N)}_+ \perp f^{(N)}_-$. Similarly, for any $m \in \Z$
                    \begin{equation*}
                        \lim_{N \to \infty} \int_{\T} z^{2m + 1} d \mu_N(z) = \lim_{N \to \infty} \int_{\T} z d \mu_N(z).
                    \end{equation*}
                    Thus, we only need to show that $\int_{\T} z d \mu_N(z) \to 1, \ N \to \infty$. Indeed, Condition \eqref{cond: 3} implies $\| z f^{(N)}_+ - f^{(N)}_- \|_{L^2(\T)} \to 0, \ N \to \infty$, and, hence,
                    \begin{align*}
                        \lim_{N \to \infty} \int_{\T} z d \mu_N(z) 
                        &= \lim_{N \to \infty} 2 \int_{\T} z f^{(N)}_+(z) \overline{f^{(N)}_-(z)} d m(z) \\
                        &= \lim_{N \to \infty} 2 \int_{\T} | f^{(N)}_-(z) |^2 d m(z) = 1.
                    \end{align*}
                    
                    Let us complete the proof. Take any smooth function $\f$ on $\T$ such that $\f(e^{it}) = e^{i 2r t}$ for $t \in [0, l] \cup [2 \pi L - l, 2\pi L]$, then, by \eqref{eq: g and h make f concentrate}, 
                    \begin{align*}
                        \lim_{N \to \infty} 2 \int_{E} e^{i2rt} f^{(N)}_{+}(e^{it}) \overline{f^{(N)}_{-}(e^{it})} \frac{dt}{2 \pi} 
                        &= \lim_{N \to \infty} 2 \int_{E} \f(e^{it}) f^{(N)}_{+}(e^{it}) \overline{f^{(N)}_{-}(e^{it})} \frac{dt}{2 \pi} \\
                        &= \lim_{N \to \infty} \int_{\T} \f(z) d \mu_N(z) \\
                        &= \int_{\T} \f(z) d \mu(z) = \frac{1 - e^{i 4 \pi L r}}{2}.
                    \end{align*}
                    This completes the proof of the proposition.
                \end{proof}
        
            \subsubsection{Construction of required functions: Idea}
                To complete the proof for the case $L - 1/2 \in \Z$, it remains to show that functions required by Proposition \ref{prop: g and h to A} indeed exist. Note that up to scaling by $2$, we can look for $g^{(N)}, h^{(N)}$ with $\| g^{(N)} \| = \| h^{(N)} \| = 1$.

                The main difficulty is presented by Condition \eqref{cond: 4}. Let us define 
                \begin{equation*}
                    T: L^2[0, 2\pi) \to L^2[0, 2\pi), \qquad T: f(s) \mapsto e^{is/2}f(s).
                \end{equation*}
                We want to find such functions $g$ and $h$ that 
                \begin{equation*}
                            g(w) = \sum_{m \in G} a_m w^m, \qquad h(w) = \sum_{m \in H} b_m w^m,  
                \end{equation*}
                with $G \cap H = \emptyset$ and $Th \approx g$. To this end, let us see how $T$ acts on the Fourier coefficients. Writing for simplicity $( \hat T b )_m = \widehat{Th}(m)$, we obtain
                \begin{equation*}
                    (\hat T b)_m = \frac{1}{\pi i} \sum_{k \in \Z} \frac{b_k}{m - k - 1/2}.
                \end{equation*}
                In other words, $i \hat T$ is a discrete Hilbert transform. So what we want is essentially to find $b$ such that $(\hat T b)_m$ almost vanishes for $m \in H$.

                The idea is the following. Consider the (continuous) Hilbert transform:
                \begin{equation*}
                    (\H f)(y) = \frac{1}{\pi} \operatorname{p.v.} \int_{\R} \frac{f(x)}{y - x}dx. 
                \end{equation*}
                It is well-known that there exists a function that almost perfectly satisfies our criteria in the continuous case. It is the arcsine density:
                \begin{equation*}
                    f(x) = \frac{\chi_{(-1,1)}(x)}{\sqrt{1 - x^2}}, 
                    \qquad (\H f)(y) = 
                    \begin{cases}
                        0,& |y| < 1, \\
                        \frac{ \sgn(y) }{\sqrt{y^2 - 1}},& |y| > 1,
                    \end{cases}
                \end{equation*}
                see, e.g., \cite{curbera2024finite} for the recent results on the uniqueness of such functions and a historical introduction.
                Thus, all we need to do is to discretize $f$ to obtain the required $b$. Since $f$ is not smooth and not even in $L^2(\R)$, the discretization is done in two steps:
                \begin{enumerate}
                    \item For $\e > 0$, approximate $f$ by $f_{\e} \in C^{\infty}(\R)$ that vanishes outside of $(-1, 1)$, and renormalize it to $\tilde f_{\e} = f_{\e}/ \| f_{\e} \|_{L^2(\R)}$.
                    \item With a fixed $\e > 0$, choose a sufficiently large $M = M(\e) \ge 1$ and take
                    \begin{equation*}
                        b_k = \frac{1}{\sqrt{M}} \tilde f_{\e} \left( \frac{k}{M} \right), \quad k \in \Z.
                    \end{equation*}
                \end{enumerate}
                By definition, we will have $H = [-M, M] \cap \Z$, and so we set $G = \Z \setminus H$. Moreover,
                \begin{equation*}
                    \| b \|^2_{\ell^2(\Z)} = \sum_{|k| \le M} |b_k|^2 = \sum_{|k| \le M} \frac{1}{M} \left| \tilde f_{\e} \left( \frac{k}{M} \right) \right|^2 \approx \| \tilde f_{\e} \|^2 = 1.
                \end{equation*}
                Meanwhile 
                \begin{equation*}
                    (i \hat T b)_m = \frac{1}{\pi} \sum_{k \in \Z} \frac{b_k}{m - k - 1/2} = \frac{1}{\sqrt{M} \pi} \sum_{|k| \le M} \frac{1}{M} \frac{\tilde f_{\e} \left( \frac{k}{M} \right)}{\frac{m - 1/2}{M} - \frac{k}{M}} \approx \frac{1}{\sqrt{M}} (\H \tilde f_{\e}) \left( \frac{m - 1/2}{M} \right),  
                \end{equation*}
                which should have small $\ell^2$ norm for $|m| \le M$. After making the coefficients for $|m| \le M$ all $0$ and renormalizing, we should obtain the required $g$ and $h$. Condition \eqref{cond: 3} that we did not mention until now should follow from $\tilde f_{\e}$ being smooth and compactly supported:
                \begin{equation*}
                    \| e^{is}h(s) - h(s) \|^2 = \sum_{|k| \le M + 1} \frac{1}{M} \left| \tilde f_{\e} \left( \frac{k + 1}{M} \right) - \tilde f_{\e} \left( \frac{k}{M} \right) \right|^2 \lesssim \sum_{|k| \le M + 1} \frac{1}{M^3} \lesssim \frac{1}{M^2} \approx 0. 
                \end{equation*}

            \subsubsection{Construction:}
                Let us proceed with the construction. We will approximate $f$ by a smooth function $f_{\e}$ that vanishes outside of $(-1,1)$ in two steps. First we approximate $f$ by a function that is not $C^{\infty}$ smooth but is in $L^2(\R)$ and can be explicitly written out, and then we approximate that function by a $C^{\infty}$ function. Specifically, for $\e > 0$, let
                \begin{equation*}
                    u_{\e}(x) = \chi_{(-1,1)}(x) \frac{\sqrt{1 - x^2}}{(1 + \e)^2 - x^2}
                \end{equation*}
                be the first approximation. For such a function, we can explicitly compute its Hilbert transform on $(-1,1)$:
                \begin{equation*}
                    \H u_{\e}(y) = \frac{\sqrt{2 \e + \e^2}}{1 + \e} \frac{y}{(1 + \e)^2 - y^2}, \quad |y| < 1.
                \end{equation*}
                By estimating
                \begin{equation*}
                    |\H u_{\e}(y)|^2 \lesssim \e \frac{|y|}{\left( (1 + \e)^2 - y^2 \right)^2}, \quad |y| < 1,
                \end{equation*}
                it can be seen that $\| \H u_{\e}(y) \|_{L^2(-1,1)}$ is bounded as $\e \to 0$. For the norm of $u_{\e}$ we have
                \begin{equation*}
                    \| u_{\e} \|^2 = 2 \int_{0}^1 \frac{(1 - x^2)dx}{\left( (1 + \e)^2 - x^2 \right)^2} \sim \int_0^1 \frac{(1 - x)dx}{(1 + \e - x)^2} \sim \log 1 / \e, \quad \e \to 0.
                \end{equation*}
                
                Now, let $f_{\e} \in C^{\infty}(-1,1)$ be such that $\| u_{\e} - f_{\e} \|_{L^2(\R)} \le 1$. 
                We have that $\| \H f_{\e} \|^2_{L^2(-1,1)}$ is bounded and $\| f_{\e} \|^2 \sim \log 1 / \e, \ \e \to 0$, so that 
                \begin{equation*}
                    \| \H \tilde f_{\e} \|^2_{L^2(-1,1)} \sim \frac{1}{\log 1 / \e}, \quad \e \to 0,    
                \end{equation*}
                where $\tilde f_{\e} = f_{\e}/ \| f_{\e} \|$. For $M \ge 1$, we define
                \begin{equation*}
                    b^{(\e, M)}_k = \frac{1}{\sqrt{M}} \tilde f_{\e} \left( \frac{k}{M} \right), \quad k \in \Z.
                \end{equation*}
                Since $\tilde f_{\e} \in C^{\infty}_c$, 
                \begin{equation} \label{eq: norm b to 1}
                    \| b^{(\e, M)} \|^2_{\ell^2(\Z)} = \sum_{|k| \le M} \frac{1}{M} \left| \tilde f_{\e} \left( \frac{k}{M} \right) \right|^2 \to \int_{-1}^1 | \tilde f_{\e} (x) |^2 dx = 1, \quad M \to \infty.
                \end{equation}
                For the discrete Hilbert transform, let us put
                \begin{equation*}
                    d^{\e, M}_m = \frac{1}{i\sqrt{M}} (\H \tilde f_{\e}) \left( \frac{m - 1/2}{M} \right),
                \end{equation*}
                so that
                \begin{equation} \label{eq: norm d to HT}
                    \sum_{|m| \le M} \left| d^{\e, M}_m \right|^2 \to \| \H \tilde f_{\e} \|^2_{L^2(-1,1)}, \quad M \to \infty.
                \end{equation}
                We will show that
                \begin{prop} \label{prop: discrete to cont HT}
                    \begin{equation} \label{eq: discrete HT to cont}
                        \left\| \hat T b^{(\e, M)} - d^{(\e, M)} \right\|^2_{\ell^2(\Z)} \to 0, \quad M \to \infty.
                    \end{equation}    
                \end{prop}

                Before we do that, let us demonstrate how the construction of $g^{(N)}$ and $h^{(N)}$ follows.
                For $N \ge 1$, fix $\e = \e_N = e^{-CN}$, where $C > 0$ is chosen sufficiently large to guarantee 
                \begin{equation*}
                    \| \H \tilde f_{\e} \|^2_{L^2(-1,1)} \le \frac{1}{8N}.    
                \end{equation*}
                First, put $\tilde b^{\e, M} = b^{\e, M}/ \| b^{\e, M} \|$. We take $b^{(N)} = \tilde b^{\e, M}$, and so $H_N = [-M, M] \cap \Z$, where we have not yet fixed a large $M \ge 1$. 

                Condition \eqref{cond: 3}: Before we finally fix $M$, let us guarantee that this condition will be satisfied. For a fixed $\e$, we have
                \begin{align*}
                    \| e^{is} h^{(N)}(e^{is}) - h^{(N)}(e^{is}) \|^2_{L^2[0, 2 \pi)} = \sum_{|k| \le M + 1} \frac{1}{M} \left| \tilde f_{\e} \left( \frac{k + 1}{M} \right) - \tilde f_{\e} \left( \frac{k}{M} \right) \right|^2 \\
                    \lesssim \sum_{|k| \le M + 1} \frac{1}{M^3} \lesssim \frac{1}{M^2} \to 0, \quad M \to \infty.
                \end{align*}
                Thus, for our choice of $M$, we will only consider $M$ so large that
                \begin{equation} \label{eq: cond 3 satisfied}
                    \| e^{is} h^{(N)}(e^{is}) - h^{(N)}(e^{is}) \|^2_{L^2[0, 2 \pi)} \le 1/N.    
                \end{equation}

                Conditions \eqref{cond: 1}, \eqref{cond: 2} and \eqref{cond: 4}: It follows from \eqref{eq: norm b to 1}, \eqref{eq: norm d to HT} and \eqref{eq: discrete HT to cont} that
                \begin{equation*}
                    \sum_{|k| \le M} \left| \hat T \tilde b^{(\e, M)}_k \right|^2 \to \| \H \tilde f_{\e} \|^2_{L^2(-1,1)}, \quad M \to \infty.
                \end{equation*}
                Now we fix $M = M_N$ to be so large that \eqref{eq: cond 3 satisfied} holds and
                \begin{equation*}
                    \sum_{|k| \le M} \left| \hat T \tilde b^{(\e, M)}_k \right|^2 \le \frac{1}{4N}.
                \end{equation*}
                Put 
                \begin{equation*}
                    C_N = \sqrt{\sum_{|k| \ge M + 1} \left| \hat T \tilde b^{(\e, M)}_k \right|^2}.
                \end{equation*}
                We can finally define $a^{(N)}$:
                \begin{equation*}
                    a^{(N)}_m = 
                    \begin{cases}
                        0, & |m| \le M, \\
                        \frac{1}{C_N} \hat T \tilde b^{(\e, M)}_m, & |m| \ge M + 1.
                    \end{cases}
                \end{equation*}
                Since $\hat T$ is unitary, $C_N \ge 1 - \frac{1}{2 \sqrt{N}} > 0$, so $a^{(N)}$ is well-defined. We recall that $b^{(N)} = \tilde b^{(\e, M)}$. By definition, we have $\| a^{(N)} \| = \| b^{(N)} \| = 1$, so that Condition \eqref{cond: 1} is satisfied up to renormalization by $2$. Similarly, Condition \eqref{cond: 2} is satisfied with $H_N = [-M, M] \cap \Z$ and $G_N = \Z \setminus H_N$. Condition \eqref{cond: 3} is satisfied since we guaranteed \eqref{eq: cond 3 satisfied}. Finally, Condition \eqref{cond: 4} is satisfied because
                \begin{align*}
                    \lim_{N \to \infty} \left\| e^{is/2} h^{(N)}(e^{is}) - g^{(N)}(e^{is}) \right\|^2_{L^2[0, 2 \pi)} 
                    = \lim_{N \to \infty} \left\|  \hat T b^{(N)} - a^{(N)} \right\|^2_{\ell^2(\Z)} \\
                    = \lim_{N \to \infty} \left\|  \hat T b^{(N)} - C_N a^{(N)} \right\|^2_{\ell^2(\Z)}
                    = \lim_{N \to \infty} \sum_{|m| \le M} \left| \hat T b^{(N)}_m \right|^2 \le \lim_{N \to \infty} \frac{1}{4N} = 0.
                \end{align*}
                This completes the construction. It remains to prove Proposition \ref{prop: discrete to cont HT}.

            \subsubsection{Proof of Proposition \ref{prop: discrete to cont HT}}
            \begin{proof}                
                To avoid dealing directly with the continuous and discrete Hilbert transforms, we will be proving the statement on the Fourier side. 
                To this end, let us put
                \begin{equation*}
                    b_M(t) = \sum_{k \in \Z} b^{(\e, M)}_k e^{i k t}, \qquad d_M(t) = \sum_{k \in \Z} d^{(\e, M)}_k e^{ikt},
                \end{equation*}
                where we omit $\e$ in the notation since it is fixed in the context of this proposition. By definition of $\hat T$, instead of proving \eqref{eq: discrete HT to cont}, we need to show that 
                \begin{equation} \label{eq: prop discrete to cont to L2}
                    \| e^{it/2}b_M(t) - d_M(t) \|_{L^2[0, 2 \pi)} \to 0, \quad M \to \infty.
                \end{equation}
                Since $b^{(\e, M)}$ and $d^{(\e, M)}$ are discretizations of $\tilde f_{\e}$ and $-i \H \tilde f_{\e}$ respectively, $b_M$ and $d_M$ have a very close relationship with the Fourier transforms of the original functions. Let us introduce the unnormalized inverse Fourier transforms of $\tilde f_{\e}$ and $- i \H \tilde f_{\e}$ respectively:
                \begin{align*}
                    F( \xi ) &= \int_{\R} \tilde f_{\e} (x) e^{i x \xi} dx, \quad \xi \in \R \\
                    D( \xi ) &= \sgn (\xi) F(\xi), \quad \xi \in \R.
                \end{align*}
                We establish this relationship. For $k \in \Z$:
                \begin{align*}
                    b^{(\e, M)}_k 
                    = \frac{1}{\sqrt{M}} \tilde f_{\e} \left( \frac{k}{M} \right) 
                    &= \frac{1}{2 \pi \sqrt{M}} \int_{\R} F(\xi) e^{-i \frac{k}{M} \xi} d \xi \\
                    &= \frac{\sqrt{M}}{2 \pi} \int_{\R} F(Mt) e^{-i k t} d t \\
                    &= \frac{\sqrt{M}}{2 \pi} \int_{[0, 2 \pi)} \sum_{l \in \Z} F(M(t + 2 \pi l)) e^{-i k t} d t,
                \end{align*}
                which means
                \begin{equation*}
                    b_M(t) = \sqrt{M} \sum_{l \in \Z} F(M(t + 2 \pi l)), \quad t \in [0, 2 \pi),
                \end{equation*}
                so that $b_M$ is a $2 \pi M$-periodization of $F$ with the scaled variable. Similarly,
                \begin{align*}
                    d^{(\e, M)}_k 
                    &= \frac{1}{i\sqrt{M}} (\H \tilde f_{\e}) \left( \frac{k - 1/2}{M} \right) \\ 
                    &= \frac{1}{2 \pi \sqrt{M}} \int_{\R} D(\xi) e^{-i \frac{k -  1/2}{M} \xi} d \xi \\
                    &= \frac{\sqrt{M}}{2 \pi} \int_{\R} D(Mt) e^{it/2} e^{-i k t} d t \\
                    &= \frac{\sqrt{M}}{2 \pi} \int_{[0, 2 \pi)} e^{it/2} \sum_{l \in \Z} D(M(t + 2 \pi l)) e^{i \pi l} e^{-i k t} d t,
                \end{align*}
                so that for almost every $t \in [0, 2 \pi)$:
                \begin{align*}
                    d_M(t) = \sqrt{M} e^{it/2} \sum_{l \in \Z} (-1)^{l} \sgn(t + 2 \pi l) F(M(t + 2 \pi l)).
                \end{align*}
                Therefore for almost every $t \in [0, 2 \pi)$:
                \begin{equation*}
                    e^{it/2}b_M(t) - d_M(t) = \sqrt{M} e^{it/2} \sum_{l \in \Z} \left( 1 -  (-1)^{l} \sgn(t + 2 \pi l) \right) F(M(t + 2 \pi l)).
                \end{equation*}
                In particular,
                \begin{equation*}
                    \| e^{it/2}b_M(t) - d_M(t) \|_{L^{\infty}[0, 2 \pi)} \le \sqrt{M} \sup_{t \in (0, 2 \pi)} \sum_{l \in \Z} \left| \left( 1 -  (-1)^{l} \sgn(t + 2 \pi l) \right) F(M(t + 2 \pi l)) \right|.
                \end{equation*}
                Note that, for $0 < t < 2 \pi$, the terms for $l = 0$ and $l = -1$ vanish. For the remaining terms, since $F$ is a function in the Schwartz class, we have a very rapid decay, in particular,
                \begin{equation*}
                    \sup_{t \in (0, 2 \pi)} \sum_{\substack{l \in \Z \\ l \ne -1, 0}} \left| \left( 1 -  (-1)^{l} \sgn(t + 2 \pi l) \right) F(M(t + 2 \pi l)) \right| \lesssim \frac{1}{M}, \quad M \to \infty.
                \end{equation*}
                We conclude that 
                \begin{equation*}
                    \| e^{it/2}b_M(t) - d_M(t) \|_{L^{\infty}[0, 2 \pi)} \to 0, \quad M \to \infty,
                \end{equation*}
                which implies the desired \eqref{eq: prop discrete to cont to L2}.
            \end{proof}

    \printbibliography
         
\end{document}